\documentclass[a4paper,fleqn]{cas-sc}

\usepackage{amscd}
\usepackage{amsmath}
\usepackage{amssymb}
\usepackage{amsthm}
\usepackage{graphicx}
\usepackage[all]{xy}
\usepackage{kotex}
\usepackage{color}
\usepackage{enumerate}

\theoremstyle{plain}
\usepackage{nameref}
\newtheorem{Theorem}{Theorem}[section]
\newtheorem{Lemma}[Theorem]{Lemma}
\newtheorem{Prop}[Theorem]{Proposition}
\newtheorem{Cor}[Theorem]{Corollary}
\newtheorem{Definition}[Theorem]{Definition}
\newtheorem*{Theorem*}{Theorem}
\newtheorem{Remark}[Theorem]{\bf{Remark}}
\newtheorem{example}[Theorem]{\bf{Example}}
\newtheorem{Conjecture}[Theorem]{Conjecture}

\usepackage[numbers]{natbib}

\def\tsc#1{\csdef{#1}{\textsc{\lowercase{#1}}\xspace}}
\tsc{WGM}
\tsc{QE}

\numberwithin{equation}{section}

\newcommand{\R}{\mathbb{R}}
\newcommand{\Ob}{\overline{\Omega}}
\newcommand{\Kc}{\mathcal{K}}
\newcommand{\Jc}{\mathcal{J}}
\newcommand{\Dc}{\mathcal{D}}
\newcommand{\Fr}{\mathfrak{F}}
\newcommand{\hpsi}{\hat{\psi}}
\newcommand{\dist}{\operatorname{dist}}
\newcommand{\Kloc}{\mathcal{K}^*_{\rm loc}}

\begin{document}
\let\WriteBookmarks\relax
\def\floatpagepagefraction{1}
\def\textpagefraction{.001}

\shorttitle{Dichotomy for time-dependent boundary sources}
\shortauthors{J. Hwang}

\title [mode = title]{A dichotomy for the global existence of solutions to heat equations and systems with time-dependent nonlinear boundary sources}

\author{Jaeho Hwang}[orcid=0000-0002-1867-034X]
\ead{hjaeho@ewha.ac.kr}
\affiliation{organization={Human-Centered Artificial Intelligence Research Institute, Ewha Womans University},
		city={Seoul},
		postcode={03760},
		country={Republic of Korea}}

\begin{abstract}
In this paper, we study the global existence and blow-up of solutions to the heat equation $u_t=\Delta u$ in a bounded domain $\Omega$ under the nonlinear boundary condition $\partial_n u+\theta u=\psi(t)u^p$ on $\Gamma_1$ and the Dirichlet condition $u=0$ on $\Gamma_2$. Here, $\partial\Omega$ is divided into two disjoint parts $\Gamma_1$ and $\Gamma_2$, each of which is a union of connected components of $\partial\Omega$, $\theta\ge0$, $p>1$, and $\psi$ is a nonnegative continuous function. More precisely, we prove that there is a global solution for sufficiently small initial data if and only if $\sup_{T>0}\int_0^T(1+(T-s)^{-1/2})\psi_1(s)ds<\infty$, where $\psi_1(t):=\psi(t)e^{-(p-1)\lambda t}$ and $\lambda$ is the principal eigenvalue of the Laplace operator under the linear part of the boundary conditions. Otherwise, every solution with nontrivial initial data blows up in finite time. The above condition consists of the integrability of $\psi_1$ and a local condition of Kato type, which comes from the boundary layer of the heat kernel and has no counterpart for interior sources. In particular, the failure of the local condition alone causes blow-up in finite time. We also obtain two-sided estimates of the blow-up time and extend the results to general nonlinearities and to systems coupled through the boundary.
\end{abstract}

\begin{highlights}
\item Necessary and sufficient condition for global solutions with small initial data
\item The criterion combines an integral condition and a local condition of Kato type
\item Failure of the local condition alone forces every nontrivial solution to blow up
\item Robin and mixed boundary conditions enter only through the principal eigenvalue
\item Results extend to general nonlinearities and to systems coupled through the boundary
\end{highlights}


\maketitle

\section{Introduction}

The heat equations with nonlinear boundary conditions describe heat propagation in a medium where heat is supplied through the boundary by a nonlinear law. As such, researchers in various fields have become interested in the blow-up phenomena and the global existence phenomena of these equations (see \cite{Hu11,Le90,QS19} and references therein).

In this paper, we discuss the global existence and blow-up of solutions to the following heat equation with a time-dependent nonlinear boundary source
\begin{equation}\tag{E}\label{E}
\begin{cases}
u_t(x,t)=\Delta u(x,t), & (x,t)\in\Omega\times(0,\infty),\\
\partial_n u(x,t)+\theta u(x,t)=\psi(t)u^p(x,t), & (x,t)\in\Gamma_1\times(0,\infty),\\
u(x,t)=0, & (x,t)\in\Gamma_2\times(0,\infty),\\
u(x,0)=u_0(x)\ge0, & x\in\Omega,
\end{cases}
\end{equation}
where $\partial_n$ denotes the outward normal derivative. Throughout this paper, we assume the following conditions.
\begin{enumerate}[(H1)]
\item $\Omega\subset\R^N$ $(N\ge1)$ is a bounded domain with a $C^{2+\alpha}$ boundary for some $\alpha\in(0,1)$. The boundary is written as $\partial\Omega=\Gamma_1\cup\Gamma_2$, where $\Gamma_1$ and $\Gamma_2$ are disjoint, each of them is a union of connected components of $\partial\Omega$, and $\Gamma_1\neq\emptyset$.
\item $\theta\ge0$ is a constant.
\item $p>1$, and $\psi$ is a nonnegative and continuous function on $[0,\infty)$ which is not identically zero.
\item $u_0\in C(\Ob)$ is nonnegative and $u_0=0$ on $\Gamma_2$.
\end{enumerate}
The case $\Gamma_2=\emptyset$ is allowed, so that \eqref{E} includes the Neumann problem $(\theta=0)$ and the Robin problem $(\theta>0)$ on the whole boundary. A typical example with $\Gamma_2\neq\emptyset$ is an annulus whose inner boundary is $\Gamma_1$ and whose outer boundary is $\Gamma_2$. Since $\Gamma_1$ and $\Gamma_2$ are unions of connected components of $\partial\Omega$, the two parts of the boundary do not meet. When $N=1$, $\Omega$ is an interval and the surface measure on $\partial\Omega$ is the counting measure.

When $\psi$ is a positive constant, $\theta=0$, and $\Gamma_2=\emptyset$, the problem \eqref{E} has been studied extensively. Levine and Payne \cite{LP74} and Walter \cite{Wa75} gave conditions under which the solutions blow up in finite time, and the blow-up set and the blow-up profile were studied in \cite{HY94,LMW91}. For the half space, the Fujita exponent $1+1/N$ was obtained in \cite{DFL94,GL96,HY96a}, and systems coupled through the boundary were studied in \cite{DFL94,HY96b}. For problems with time-dependent coefficients in the equation or in the boundary condition, sufficient conditions for blow-up and bounds for the blow-up time were obtained by energy methods (see \cite{DS16,DS18,FW15,PP12} and references therein).

On the other hand, for the reaction-diffusion equation $u_t=\Delta u+\psi(t)u^p$ under the Dirichlet boundary condition, P. Meier \cite{Me90} proved that there is a global solution for sufficiently small data if $\int_0^\infty\psi(t)e^{-(p-1)\lambda_1t}dt<\infty$, and that every nontrivial solution blows up in finite time if $\limsup_{t\to\infty}e^{-(p-1)\lambda_1t}\int_0^t\psi(s)ds=\infty$, where $\lambda_1$ is the first Dirichlet eigenvalue. The gap between these two conditions was closed in \cite{CH24}. More precisely, it was shown in \cite{CH24} that, under the linear mixed boundary conditions including the Dirichlet, Neumann, and Robin conditions, every nontrivial solution blows up in finite time if and only if $\int_0^\infty\psi(t)e^{-(p-1)\lambda_0t}dt=\infty$, where $\lambda_0$ is the principal eigenvalue of the corresponding Laplace operator. A dichotomy of the same type for reaction-diffusion systems was obtained in \cite{CH26} (see also \cite{CL15}).

For boundary sources with time-dependent coefficients, Gladkov and his coauthors obtained results which are closely related to ours. Gladkov and Kavitova \cite{GK16} observed that the solution of the linear problem $v_t=\Delta v$ in $\Omega$ with $\partial_n v=g(t)$ on $\partial\Omega$ is bounded if and only if $\int_0^\infty g(t)dt<\infty$ and
\[
\sup_{t\ge t_0}\int_{t-t_0}^t\frac{g(\tau)}{\sqrt{t-\tau}}d\tau<\infty
\]
for some $t_0>0$, and they applied it to a problem with a nonlinear nonlocal boundary condition. Gladkov and Guedda \cite{GG20} studied the problem $u_t=\Delta u+\psi_I(t)f(u)$ in $\Omega$ with $\partial_n u=\psi_B(t)g(u)$ on $\partial\Omega$. Under suitable conditions on $f$ and $g$, they proved that every nontrivial solution blows up in finite time if $\int_0^\infty\psi_B(t)dt=\infty$, and that there are bounded global solutions for small data if $\int_0^\infty(\psi_I(t)+\psi_B(t))dt<\infty$ and $\psi_B$ satisfies the above local condition. A similar weighted condition appears in \cite{G17} for a problem with absorption and a nonlocal boundary condition. In \cite{G17,GG20,GK16}, it was pointed out that the local condition is optimal for the existence of bounded global solutions. However, as far as we know, it has not been shown whether the failure of the local condition forces the solutions to blow up in finite time.

From this point of view, we are interested in whether the local condition is necessary for the existence of global solutions, including unbounded ones, and whether its failure forces every nontrivial solution to blow up in finite time. We are also interested in the necessary and sufficient condition under the Robin and mixed boundary conditions, where the principal eigenvalue is positive and the principal eigenfunction is not constant. In other words, the purpose of this paper is to give a necessary and sufficient condition for the existence of global solutions to \eqref{E} for sufficiently small data, and to show that every nontrivial solution blows up in finite time otherwise.

Before getting into the main results, we introduce some notation. Let $\lambda\ge0$ be the principal eigenvalue of $-\Delta$ under the boundary conditions $\partial_n\phi+\theta\phi=0$ on $\Gamma_1$ and $\phi=0$ on $\Gamma_2$, and let $\phi$ be the corresponding positive eigenfunction normalized by $\max_{\Ob}\phi=1$ (see Lemma \ref{lem:eigen}). Note that $\lambda=0$ if and only if $\theta=0$ and $\Gamma_2=\emptyset$, in which case $\phi\equiv1$. We define
\begin{equation}\label{eq:K}
K(\tau):=1+\tau^{-1/2}\quad(\tau>0),\qquad \psi_1(t):=\psi(t)e^{-(p-1)\lambda t}\quad(t\ge0),
\end{equation}
and
\begin{equation}\label{eq:Kc}
\Kc(T):=\int_0^TK(T-s)\psi_1(s)ds\quad(T>0),\qquad \Kc^*:=\sup_{T>0}\Kc(T)\in(0,\infty].
\end{equation}
The kernel $K$ describes the behavior of the heat supplied through the boundary. For small time, the heat supplied through $\Gamma_1$ stays in a boundary layer of width $\sqrt t$, which produces the factor $t^{-1/2}$. For large time, the heat is distributed over the whole domain, which produces the factor $1$ (see Lemma \ref{lem:layer}).

We say that a solution $u$ of \eqref{E} exists globally, whenever its maximal existence time $T^*$ is infinite. Also, we say that $u$ blows up in finite time, whenever $T^*<\infty$. In this case, $\limsup_{t\to T^*}\|u(\cdot,t)\|_{L^\infty(\Omega)}=\infty$ (see Section \ref{sec:sol} for the precise definition of solutions). We say that there is a global solution to \eqref{E} for sufficiently small data, whenever there exists $\varepsilon>0$ such that the solution of \eqref{E} exists globally for every $u_0$ satisfying (H4) and $u_0\le\varepsilon\phi$. Also, we say that a solution of \eqref{E} is nontrivial, whenever its initial data $u_0$ is not identically zero.

Now, we state the main result for the equation \eqref{E}.

\begin{Theorem}\label{thm:main}
Assume (H1)-(H4). Then the following statements hold.
\begin{enumerate}[(i)]
\item If $\Kc^*<\infty$, then there exists $\varepsilon_*>0$ such that the solution $u$ of \eqref{E} exists globally whenever $u_0\le\varepsilon_*\phi$. Moreover, $u(x,t)\le2\varepsilon_*e^{-\lambda t}\phi(x)$ for all $(x,t)\in\Ob\times[0,\infty)$.
\item If $\Kc^*=\infty$, then every solution of \eqref{E} with nontrivial initial data blows up in finite time.
\end{enumerate}
In other words, there is a global solution to \eqref{E} for sufficiently small data if and only if $\Kc^*<\infty$.
\end{Theorem}

When $\Gamma_2=\emptyset$, the condition $u_0\le\varepsilon_*\phi$ holds whenever $\|u_0\|_{L^\infty(\Omega)}$ is small, since $\min_{\Ob}\phi>0$. In general, it can be replaced by the smallness of $\|u_0\|_{L^\infty(\Omega)}$ (see Remark \ref{rem:supnorm}).

The condition $\Kc^*<\infty$ consists of two parts. In fact, $\Kc^*<\infty$ if and only if $\psi_1\in L^1(0,\infty)$ and
\begin{equation}\label{eq:Kato}
\Kloc:=\sup_{t\ge1}\int_{t-1}^t\frac{\psi_1(s)}{\sqrt{t-s}}ds<\infty
\end{equation}
(see Proposition \ref{prop:equiv}). We call \eqref{eq:Kato} the local condition. It controls the singular part of the kernel $K$ on each time window of unit length, and it is a condition of Kato type in the sense that the singular kernel $(t-s)^{-1/2}$ is integrated against $\psi_1$ uniformly in time. For example, \eqref{eq:Kato} holds if $\sup_{t\ge1}\|\psi_1\|_{L^q(t-1,t)}<\infty$ for some $q\in(2,\infty]$, or if $\psi_1\in L^1(0,\infty)$ is nonincreasing on $[t_1,\infty)$ for some $t_1\ge0$.

It is worth noting that Theorem \ref{thm:main} contains the following new features. First, Theorem \ref{thm:main} (ii) shows that the failure of the local condition \eqref{eq:Kato} alone forces every nontrivial solution to blow up in finite time, even when $\psi_1\in L^1(0,\infty)$. As far as we know, this is new even for the Neumann problem. Second, for the reaction-diffusion equation $u_t=\Delta u+\psi(t)u^p$ with the same linear boundary conditions as in \eqref{E}, the condition $\psi_1\in L^1(0,\infty)$ alone is necessary and sufficient for the existence of global solutions for sufficiently small data (see \cite{CH24}). Therefore, the local condition \eqref{eq:Kato} comes from the boundary source. In fact, there is a continuous function $\psi$ such that this reaction-diffusion equation has global solutions for sufficiently small data, while every nontrivial solution of \eqref{E} blows up in finite time (see Example \ref{ex:spike}). Third, Theorem \ref{thm:main} covers the Robin and mixed boundary conditions, where $\lambda>0$ and $\phi$ is not constant. For example, if $\lambda>0$ and $\psi(t)=e^{\gamma t}$ with $\gamma>0$, then the critical exponent is $p^*=1+\gamma/\lambda$, and the critical case $p=p^*$ belongs to the blow-up case (see Corollary \ref{cor:weight}).

The proof of Theorem \ref{thm:main} is based on two tools. The first one is a two-sided estimate of the boundary layer of the heat kernel (Lemma \ref{lem:layer}), which holds uniformly for all $t>0$ including the singular regime of small time. The second one is a comparison lemma which freezes the kernel at the final time (Lemma \ref{lem:frozen}). It converts the Volterra inequality satisfied by the minimum of the trace of $u$ on $\Gamma_1$ into an ordinary differential inequality. Comparison arguments of this type are known in the study of blow-up for Volterra equations with the Abel kernel (see \cite{BY12,KOR13,RLO93,RO96}). We combine such a comparison with the uniform lower estimate of the boundary layer, and this gives the necessary condition including the local condition \eqref{eq:Kato}.

The same method gives some further results for the single equation. We obtain two-sided estimates of the blow-up time in terms of the same functional $\Kc$ (Corollary \ref{cor:time}). We also extend Theorem \ref{thm:main} to the general nonlinearity $\psi(t)f(u)$ under the same conditions on $f$ as in \cite{CH24} (Theorem \ref{thm:f}). In this case, the criterion is given by the functional $\Kc^*$ with $\psi_1(s)$ replaced by $\psi(s)f(\varepsilon e^{-\lambda s})/(\varepsilon e^{-\lambda s})$. The problem with both interior and boundary sources is discussed in Remark \ref{rem:IB}.

Next, we consider the following system coupled through the boundary
\begin{equation}\tag{S}\label{S}
\begin{cases}
u_t=\Delta u,\quad v_t=\Delta v, & (x,t)\in\Omega\times(0,\infty),\\
\partial_n u+\theta u=\psi(t)v^p,\quad \partial_n v+\theta v=\psi(t)u^q, & (x,t)\in\Gamma_1\times(0,\infty),\\
u=v=0, & (x,t)\in\Gamma_2\times(0,\infty),\\
u(x,0)=u_0(x),\quad v(x,0)=v_0(x), & x\in\Omega,
\end{cases}
\end{equation}
where $p\ge q\ge1$, $pq>1$, and both $u_0$ and $v_0$ satisfy (H4). This is the boundary version of the reaction-diffusion systems studied in \cite{CL15,CH26}. As in \cite{CH26}, we put
\begin{equation}\label{eq:cstar}
c^*:=\lambda\frac{pq-1}{p+1},\qquad \kappa:=\lambda\frac{p-q}{p+1},\qquad \hpsi(t):=\psi(t)e^{-c^*t}.
\end{equation}
When $p=q$, we have $c^*=(p-1)\lambda$ and $\hpsi=\psi_1$. Global solutions for sufficiently small data are understood as before, with the condition $(u_0,v_0)\le(\varepsilon\phi,\varepsilon\phi)$. For $p>q$, we need the following regularity condition on time windows of unit length.
\begin{enumerate}
\item[(R)] There exist $t_R\ge0$ and $d\in(0,1]$ such that $d\,\hpsi(t)\le\hpsi(s)\le d^{-1}\hpsi(t)$ for all $s,t\ge t_R$ with $|s-t|\le1$.
\end{enumerate}
For example, if $\psi(t)=e^{\gamma t}(1+t)^\sigma(\log(e+t))^\rho$ with $\gamma,\sigma,\rho\in\R$, then $\hpsi$ satisfies (R). The condition (R) is equivalent to the condition (M) in \cite{CH26} restricted to $[t_R,\infty)$ (see Remark \ref{rem:RM}). Now, we state the main result for the system \eqref{S}.

\begin{Theorem}\label{thm:sys}
Assume (H1)-(H3) and let $p\ge q\ge1$ with $pq>1$.
\begin{enumerate}[(i)]
\item Let $p=q$. Then there is a global solution to \eqref{S} for sufficiently small data if and only if $\Kc^*<\infty$. Moreover, if $\Kc^*=\infty$, then every solution of \eqref{S} with $(u_0,v_0)\not\equiv(0,0)$ blows up in finite time.
\item Let $p>q$ and $\lambda>0$. If $\hpsi\in L^{p+1}(0,\infty)$, then there is a global solution to \eqref{S} for sufficiently small data.
\item Let $p>q$ and assume that $\hpsi$ satisfies (R). If $\hpsi\notin L^{p+1}(0,\infty)$, then every solution of \eqref{S} with $(u_0,v_0)\not\equiv(0,0)$ blows up in finite time. If, in addition, $\lambda>0$, then there is a global solution to \eqref{S} for sufficiently small data if and only if $\hpsi\in L^{p+1}(0,\infty)$.
\item Let $p>q$ and $\lambda=0$. Then there is a global solution to \eqref{S} for sufficiently small data if and only if $\Kc^*<\infty$. Moreover, if $\Kc^*=\infty$, then every solution of \eqref{S} with $(u_0,v_0)\not\equiv(0,0)$ blows up in finite time.
\end{enumerate}
\end{Theorem}

Theorem \ref{thm:sys} (i) and (iii) are the boundary versions of \cite[Theorems 1.3 and 1.4]{CH26}, and the rate $c^*$ is consistent with the critical curve obtained in \cite{BZW13} for systems with exponentially weighted interior sources when the two weights coincide. It is worth noting that Theorem \ref{thm:sys} (ii) requires no local condition such as \eqref{eq:Kato}. Since $p+1>2$, the integrability of $\hpsi^{p+1}$ absorbs the singularity $\tau^{-1/2}$ of the boundary layer by H\"older's inequality. On the other hand, the assumption $\lambda>0$ cannot be removed in (ii) and in the last statement of (iii). For example, if $\lambda=0$, $p=2$, $q=1$, and $\psi(t)=(1+t)^{-1/2}$, then $\hpsi=\psi\in L^3(0,\infty)$, but every nontrivial solution blows up in finite time by (iv), since $\int_0^\infty\psi(t)dt=\infty$. The reason is as follows. When $\lambda>0$, the second component relaxes at the rate $\kappa>0$ after a normalization (see \eqref{eq:ode2}), and this relaxation produces the exponent $p+1$. When $\lambda=0$, the relaxation disappears and the system behaves like the single equation. Also, the condition (R) cannot be removed in the last statement of (iii) (see Remark \ref{rem:spike2}).

We organize this paper as follows. In Section \ref{sec:pre}, we collect the properties of the principal eigenpair and the heat kernel, and we prove the two-sided estimates of the boundary layer and the comparison lemma with the frozen kernel. In Section \ref{sec:single}, we prove Theorem \ref{thm:main} and discuss its consequences, such as the comparison with interior sources, power-exponential weights, two-sided estimates of the blow-up time, and general nonlinearities. In Section \ref{sec:sys}, we deal with the system \eqref{S} and prove Theorem \ref{thm:sys}. At the end of Section \ref{sec:sys}, we give a conjecture and some open problems.

\section{Preliminaries}\label{sec:pre}

\subsection{The principal eigenpair and the heat kernel}

Let
\begin{equation}\label{eq:Rayleigh}
\lambda:=\inf\left\{\frac{\int_\Omega|\nabla w|^2dx+\theta\int_{\Gamma_1}w^2dS}{\int_\Omega w^2dx}\ \middle|\ w\in H^1(\Omega)\setminus\{0\},\ w=0\text{ on }\Gamma_2\right\}.
\end{equation}

\begin{Lemma}\label{lem:eigen}
Assume (H1) and (H2). Then the infimum $\lambda$ in \eqref{eq:Rayleigh} is attained by a function $\phi\in C^{2+\alpha}(\Ob)$, which satisfies
\[
-\Delta\phi=\lambda\phi\ \text{ in }\Omega,\qquad \partial_n\phi+\theta\phi=0\ \text{ on }\Gamma_1,\qquad \phi=0\ \text{ on }\Gamma_2.
\]
Moreover, $\phi$ can be chosen so that $\phi>0$ in $\Omega\cup\Gamma_1$, $\max_{\Ob}\phi=1$, and $\partial_n\phi<0$ on $\Gamma_2$. Also, $\lambda=0$ if and only if $\theta=0$ and $\Gamma_2=\emptyset$, in which case $\phi\equiv1$. Finally, $c_0:=\min_{\Gamma_1}\phi>0$.
\end{Lemma}

\begin{proof}
The existence of a nonnegative minimizer and its regularity are standard (see \cite{CCLG02,GT01} and \cite[Lemma 2.1]{CH24}). Since $\phi\ge0$ is not identically zero and $-\Delta\phi=\lambda\phi\ge0$, the strong maximum principle and the connectedness of $\Omega$ imply that $\phi>0$ in $\Omega$, and the Hopf lemma gives $\partial_n\phi<0$ on $\Gamma_2$. If $\lambda=0$, then $\nabla\phi=0$ by \eqref{eq:Rayleigh}, and hence $\phi$ is a nonzero constant. This implies $\Gamma_2=\emptyset$ and $\theta\int_{\Gamma_1}\phi^2dS=0$, that is, $\theta=0$. The converse is clear by taking $w\equiv1$ in \eqref{eq:Rayleigh}. To show $c_0>0$, suppose that $\phi(x_0)=0$ for some $x_0\in\Gamma_1$. Then $x_0$ is a minimum point of $\phi$ on $\Ob$, and the Hopf lemma gives $\partial_n\phi(x_0)<0$. However, the boundary condition gives $\partial_n\phi(x_0)=-\theta\phi(x_0)=0$, which is a contradiction. Since $\Gamma_1$ is compact, we obtain $c_0>0$.
\end{proof}

Throughout this paper, $\lambda$ and $\phi$ denote the principal eigenvalue and the principal eigenfunction in Lemma \ref{lem:eigen}, and $c_0=\min_{\Gamma_1}\phi$.

Let $(S(t))_{t\ge0}$ be the heat semigroup associated with the linear problem
\begin{equation}\label{eq:linear}
w_t=\Delta w\ \text{ in }\Omega\times(0,\infty),\qquad \partial_nw+\theta w=0\ \text{ on }\Gamma_1\times(0,\infty),\qquad w=0\ \text{ on }\Gamma_2\times(0,\infty),
\end{equation}
and let $G(x,y,t)$ be its kernel, so that $(S(t)f)(x)=\int_\Omega G(x,y,t)f(y)dy$. It is well known that $G\ge0$, $G(x,y,t)=G(y,x,t)$, and the Chapman-Kolmogorov identity
\[
\int_\Omega G(x,z,t)G(z,y,s)dz=G(x,y,t+s)
\]
holds. Also, $S(t)\phi=e^{-\lambda t}\phi$ and $S(t)1\le1$, where the latter follows from $\theta\ge0$. We denote by $G_N$ the heat kernel of the Neumann problem on $\Omega$, and by $\sigma$ the surface measure on $\partial\Omega$. We use the following standard facts.
\begin{enumerate}[(G1)]
\item $G$ and $G_N$ are continuous on $\Ob\times\Ob\times(0,\infty)$. For each $y\in\Ob$, the functions $G(\cdot,y,\cdot)$ and $G_N(\cdot,y,\cdot)$ are of class $C^{2,1}$ on $\Ob\times(0,\infty)$ and satisfy the heat equation with the respective homogeneous boundary conditions. For each $f\in L^\infty(\Omega)$, the function $(x,t)\mapsto(S(t)f)(x)$ is of class $C^{2,1}$ on $\Ob\times(0,\infty)$ and satisfies \eqref{eq:linear}. If $f\in C(\Ob)$ and $f=0$ on $\Gamma_2$, then $S(t)f\to f$ uniformly on $\Ob$ as $t\to0$. Also, the weak maximum principle holds for the heat equation on cylinders over arbitrary bounded open sets (see \cite{Fr64,LSU68}).
\item There exists $C_N>0$ such that $G_N(x,y,t)\le C_Nt^{-N/2}e^{-|x-y|^2/(C_Nt)}$ for all $x,y\in\Ob$ and $0<t\le1$ (see \cite{Da89,Ou05}).
\item There exist $c_N>0$ and $t_N\in(0,1]$ such that $\int_{\partial\Omega}G_N(x,y,t)dS(y)\ge c_Nt^{-1/2}$ for all $x\in\partial\Omega$ and $0<t\le t_N$. This follows from the near-diagonal lower bound $G_N(x,y,t)\ge c\,t^{-N/2}$ for $|x-y|\le\sqrt t$ and small $t$, which is a consequence of the two-sided Gaussian estimates for the Neumann heat kernel on inner uniform domains \cite{GSC11}, together with the lower bound $\sigma(\partial\Omega\cap B(x,r))\ge c\,r^{N-1}$ for $x\in\partial\Omega$ and small $r$. When $N=1$, it follows from $G_N(x,x,t)\ge c\,t^{-1/2}$. Similar two-sided estimates can be found in \cite{GK16,HY96b,Ka83}.
\item $0\le G\le G_N$ on $\Ob\times\Ob\times(0,\infty)$ (see \cite{Ou05}).
\item If $f\in L^\infty(\Omega)$ is nonnegative and not identically zero and $t>0$, then $S(t)f\in C^1(\Ob)$, $S(t)f>0$ in $\Omega\cup\Gamma_1$, and $\partial_nS(t)f<0$ on $\Gamma_2$. This follows from the strong maximum principle, the parabolic Hopf lemma, and the regularity up to the boundary. The positivity on $\Gamma_1$ is proved in the same way as $c_0>0$ in Lemma \ref{lem:eigen}.
\item There exists $C_\sigma>0$ such that $\sigma(\partial\Omega\cap B(x,r))\le C_\sigma r^{N-1}$ for all $x\in\R^N$ and $r>0$. Consequently, for each $C>0$, there exists $C'>0$ such that $\int_{\partial\Omega}t^{-N/2}e^{-|x-y|^2/(Ct)}dS(y)\le C't^{-1/2}$ for all $x\in\Ob$ and $0<t\le1$.
\end{enumerate}

The following lemma gives two-sided estimates of the heat supplied through $\Gamma_1$ in terms of the function $K$ in \eqref{eq:K}.

\begin{Lemma}\label{lem:layer}
Assume (H1) and (H2), and let $w(x,t):=\int_{\Gamma_1}G(x,y,t)dS(y)$ for $x\in\Ob$ and $t>0$. Then there exist constants $C_1>0$ and $c_1>0$ such that the following statements hold.
\begin{enumerate}[(a)]
\item $w(x,t)\le C_1K(t)e^{-\lambda t}\phi(x)$ for all $x\in\Ob$ and $t>0$.
\item $w(x,t)\ge c_1K(t)e^{-\lambda t}$ for all $x\in\Gamma_1$ and $t>0$.
\item For each nonnegative and nontrivial $f\in L^\infty(\Omega)$ and each $t_0>0$, there exists a constant $c(f,t_0)>0$ such that $S(t)f\ge c(f,t_0)e^{-\lambda t}\phi$ on $\Ob$ for all $t\ge t_0$.
\end{enumerate}
\end{Lemma}

\begin{proof}
(c) Put $g:=S(t_0)f$. By (G5) and Lemma \ref{lem:eigen}, both $g$ and $\phi$ belong to $C^1(\Ob)$, are positive in $\Omega\cup\Gamma_1$, vanish on $\Gamma_2$, and have negative normal derivatives on $\Gamma_2$. Hence the quotient $g/\phi$ extends to a continuous function on $\Ob$, whose value at $z\in\Gamma_2$ is $\partial_ng(z)/\partial_n\phi(z)>0$. Since $\Ob$ is compact, there exists $c'>0$ such that $g\ge c'\phi$ on $\Ob$. Therefore, we obtain
\[
S(t)f=S(t-t_0)g\ge c'S(t-t_0)\phi=c'e^{-\lambda(t-t_0)}\phi\ge c'e^{-\lambda t}\phi
\]
for all $t\ge t_0$, which implies (c) with $c(f,t_0)=c'$.

(a) We first consider the case $0<t\le1$. By (G2), (G4), and (G6), there exists $C'>0$ such that
\begin{equation}\label{eq:wC}
w(x,t)\le\int_{\partial\Omega}G_N(x,y,t)dS(y)\le C't^{-1/2},\qquad x\in\Ob,\ 0<t\le1.
\end{equation}
If $\Gamma_2=\emptyset$, then $\min_{\Ob}\phi>0$, and \eqref{eq:wC} gives $w(x,t)\le C''t^{-1/2}\phi(x)$ for $x\in\Ob$ and $0<t\le1$, where $C'':=C'/\min_{\Ob}\phi$.

Now, assume $\Gamma_2\neq\emptyset$. Put $\delta_0:=\dist(\Gamma_1,\Gamma_2)>0$, $\delta:=\delta_0/3$, and
\[
U:=\{x\in\Ob\mid \dist(x,\Gamma_2)<\delta\},\qquad V:=U\cap\Omega,\qquad \Sigma:=\{x\in\Ob\mid \dist(x,\Gamma_2)=\delta\}.
\]
Since every point of $\Gamma_1$ has distance at least $3\delta$ from $\Gamma_2$, we have $U\cap\partial\Omega=\Gamma_2$ and $\partial V\subset\Gamma_2\cup\Sigma$, and $\Sigma$ is a compact subset of $\Omega$. Also, $\Sigma\neq\emptyset$ by the intermediate value theorem, since $\Ob$ is connected and $\dist(\cdot,\Gamma_2)$ vanishes on $\Gamma_2$ and is at least $3\delta$ on $\Gamma_1$. If $x\in\Ob\setminus U$, then $\phi(x)\ge c_U:=\min_{\Ob\setminus U}\phi>0$, and \eqref{eq:wC} gives $w(x,t)\le(C'/c_U)t^{-1/2}\phi(x)$.

If $x\in\overline U$ and $y\in\Gamma_1$, then $|x-y|\ge2\delta$. Hence (G2) and (G4) imply that
\[
G(x,y,t)\le\mu(t):=C_Nt^{-N/2}e^{-4\delta^2/(C_Nt)},\qquad x\in\overline U,\ y\in\Gamma_1,\ 0<t\le1,
\]
where $\mu$ is bounded on $(0,1]$ and $\mu(t)\to0$ as $t\to0$. Therefore, $w\le M_\delta:=\sigma(\Gamma_1)\sup_{(0,1]}\mu$ on $\overline U\times(0,1]$, and $w(\cdot,t)\to0$ uniformly on $\overline U$ as $t\to0$. For each $\varepsilon'\in(0,1]$, the Chapman-Kolmogorov identity gives $w(\cdot,s)=S(s-\varepsilon')w(\cdot,\varepsilon')$ for $s\ge\varepsilon'$, where $w(\cdot,\varepsilon')$ is bounded by \eqref{eq:wC}. Hence, by (G1), $w$ is of class $C^{2,1}$ on $\Ob\times(0,\infty)$ and satisfies \eqref{eq:linear}. In particular, $w$ satisfies the heat equation in $V\times(0,\infty)$ and vanishes on $\Gamma_2\times(0,\infty)$. Put $W(x,t):=Ae^{\lambda t}\phi(x)$ with $A:=M_\delta/\min_\Sigma\phi$. Then $W_t-\Delta W=2\lambda W\ge0$. Fix $\varepsilon\in(0,1)$ and put $\eta_\varepsilon:=\sup_{\overline U}w(\cdot,\varepsilon)$. On the parabolic boundary of $V\times(\varepsilon,1]$, we have $w\le M_\delta\le W$ on $\Sigma$, $w=W=0$ on $\Gamma_2$, and $w-W\le\eta_\varepsilon$ at $t=\varepsilon$. By the weak maximum principle, we obtain $w\le W+\eta_\varepsilon$ in $V\times[\varepsilon,1]$. Letting $\varepsilon\to0$, we have $w\le W\le Ae^{\lambda}\phi$ in $V\times(0,1]$. Combining the above estimates, we obtain
\[
w(x,t)\le C''t^{-1/2}\phi(x),\qquad x\in\Ob,\ 0<t\le1,
\]
where $C'':=\max\{C'/c_U,\,Ae^\lambda\}$.

For $t\ge1$, the Chapman-Kolmogorov identity gives
\[
w(\cdot,t)=S(t-1)w(\cdot,1)\le C''S(t-1)\phi=C''e^{-\lambda(t-1)}\phi.
\]
Since $t^{-1/2}\le K(t)\le e^\lambda K(t)e^{-\lambda t}$ for $0<t\le1$ and $K(t)\ge1$ for $t\ge1$, we obtain (a) with $C_1:=C''e^\lambda$.

(b) We first consider small time. Fix $t\in(0,1]$ and $\varepsilon\in(0,t/2)$. As in the proof of (a), $w$ is of class $C^{2,1}$ on $\Ob\times(0,\infty)$ and satisfies \eqref{eq:linear}. Since $w\ge0$ vanishes on $\Gamma_2$, we have $\partial_nw=-\theta w$ on $\Gamma_1$ and $\partial_nw=-|\partial_nw|$ on $\Gamma_2$. Applying Green's formula to $w$ and the Neumann heat kernel on $\Omega\times(\varepsilon,t)$, we obtain
\begin{equation}\label{eq:Green}
\begin{aligned}
w(x,t)={}&\int_\Omega G_N(x,z,t-\varepsilon)w(z,\varepsilon)dz-\theta\int_\varepsilon^t\int_{\Gamma_1}G_N(x,z,t-s)w(z,s)dS(z)ds\\
&-\int_\varepsilon^t\int_{\Gamma_2}G_N(x,z,t-s)|\partial_nw(z,s)|dS(z)ds
\end{aligned}
\end{equation}
for $x\in\Ob$. Also, integrating the identity
\[
\frac{d}{ds}\int_\Omega w(z,s)dz=-\theta\int_{\Gamma_1}w(z,s)dS(z)-\int_{\Gamma_2}|\partial_nw(z,s)|dS(z)
\]
over $[\varepsilon,t]$ and using $\int_\Omega w(z,\varepsilon)dz=\int_{\Gamma_1}(S(\varepsilon)1)(y)dS(y)\le\sigma(\Gamma_1)$, which follows from the symmetry of $G$, we obtain
\begin{equation}\label{eq:flux}
\int_\varepsilon^t\int_{\Gamma_2}|\partial_nw(z,s)|dS(z)ds\le\sigma(\Gamma_1).
\end{equation}

Now, let $x\in\Gamma_1$. Then \eqref{eq:Green} gives
\[
w(x,t)\ge\int_\Omega G_N(x,z,t-\varepsilon)w(z,\varepsilon)dz-I_1-I_2,
\]
where
\[
I_1:=\theta\int_0^t\int_{\Gamma_1}G_N(x,z,t-s)w(z,s)dS(z)ds,\qquad I_2:=\int_\varepsilon^t\int_{\Gamma_2}G_N(x,z,t-s)|\partial_nw(z,s)|dS(z)ds.
\]
By (a) and $\phi\le1$, we have $w(z,s)\le2C_1s^{-1/2}$ for $0<s\le1$. Also, $\int_{\Gamma_1}G_N(x,z,\tau)dS(z)\le C'\tau^{-1/2}$ for $0<\tau\le1$ by \eqref{eq:wC}. Hence
\[
I_1\le2\theta C_1C'\int_0^ts^{-1/2}(t-s)^{-1/2}ds=2\pi\theta C_1C'.
\]
Here, we note that the proof of (a) does not use (b). If $\Gamma_2=\emptyset$, then $I_2=0$. If $\Gamma_2\neq\emptyset$ and $z\in\Gamma_2$, then $|x-z|\ge\delta_0$, and (G2) gives
\[
G_N(x,z,\tau)\le M_0:=\sup_{0<\tau\le1}C_N\tau^{-N/2}e^{-\delta_0^2/(C_N\tau)}<\infty,\qquad 0<\tau\le1.
\]
Hence \eqref{eq:flux} implies $I_2\le M_0\sigma(\Gamma_1)$.

Next, we show that the first term on the right-hand side converges to $w_N(x,t):=\int_{\Gamma_1}G_N(x,y,t)dS(y)$ as $\varepsilon\to0$. By the symmetry of $G$, this term is equal to $\int_{\Gamma_1}(S(\varepsilon)f_\varepsilon)(y)dS(y)$, where $f_\varepsilon:=G_N(x,\cdot,t-\varepsilon)$. If $\Gamma_2=\emptyset$, let $\chi\equiv1$. Otherwise, let $\chi\in C(\Ob)$ satisfy $0\le\chi\le1$, $\chi=1$ on $\{\dist(\cdot,\Gamma_1)\le\delta_0/3\}$, and $\chi=0$ on $\{\dist(\cdot,\Gamma_1)\ge2\delta_0/3\}$. Since $\chi f_0\in C(\Ob)$ vanishes on $\Gamma_2$, (G1) gives $S(\varepsilon)(\chi f_0)\to\chi f_0=f_0$ uniformly on $\Gamma_1$. Also, $|S(\varepsilon)(\chi(f_\varepsilon-f_0))|\le\|f_\varepsilon-f_0\|_{L^\infty(\Omega)}\to0$ by (G1) and $S(\varepsilon)1\le1$. Finally, if $y\in\Gamma_1$ and $\chi(z)<1$, then $|y-z|\ge\delta_0/3$, and hence (G2) and (G4) imply that
\[
|S(\varepsilon)((1-\chi)f_\varepsilon)(y)|\le|\Omega|\,C_N\varepsilon^{-N/2}e^{-\delta_0^2/(9C_N\varepsilon)}\sup_{t/2\le\tau\le t}\|G_N(x,\cdot,\tau)\|_{L^\infty(\Omega)}\to0
\]
as $\varepsilon\to0$. Therefore, letting $\varepsilon\to0$, we obtain
\[
w(x,t)\ge w_N(x,t)-2\pi\theta C_1C'-M_0\sigma(\Gamma_1),\qquad x\in\Gamma_1,\ 0<t\le1.
\]
Similarly, (G3) gives $w_N(x,t)\ge c_Nt^{-1/2}-M_0\sigma(\Gamma_2)$ for $0<t\le t_N$. Put $C_3:=2\pi\theta C_1C'+M_0(\sigma(\Gamma_1)+\sigma(\Gamma_2))$, where the terms involving $M_0$ are absent when $\Gamma_2=\emptyset$. Then we obtain
\[
w(x,t)\ge c_Nt^{-1/2}-C_3\ge\frac{c_N}{2}t^{-1/2},\qquad x\in\Gamma_1,\ 0<t\le\tau_0,
\]
where $\tau_0:=\min\{t_N,(c_N/(2C_3+2))^2\}$.

Next, we consider the case $t\ge\tau_0$. Put $f:=w(\cdot,\tau_0/2)$. By (a), (G1), and the above estimate, $f$ is bounded, nonnegative, and continuous on $\Ob$, and it is positive on $\Gamma_1$. Hence $f$ is not identically zero in $L^\infty(\Omega)$. Since $w(\cdot,t)=S(t-\tau_0/2)f$ by the Chapman-Kolmogorov identity, (c) implies that
\[
w(x,t)\ge c(f,\tau_0/2)e^{-\lambda(t-\tau_0/2)}\phi(x)\ge c_4e^{-\lambda t},\qquad x\in\Gamma_1,\ t\ge\tau_0,
\]
where $c_4:=c(f,\tau_0/2)c_0$.

Finally, we have $K(t)e^{-\lambda t}\le2t^{-1/2}$ for $0<t\le1$, and $K(t)e^{-\lambda t}\le2\tau_0^{-1/2}e^{-\lambda t}$ for $t\ge\tau_0$, since $\tau_0\le1$. Therefore, (b) holds with $c_1:=\min\{c_N/4,\,c_4\tau_0^{1/2}/2\}$.
\end{proof}

\subsection{Solutions and the comparison principle}\label{sec:sol}

For a continuous function $f$ on $\Gamma_1\times[0,T)$, we define
\begin{equation}\label{eq:D}
\Dc[f](x,t):=\int_0^t\int_{\Gamma_1}G(x,y,t-s)f(y,s)dS(y)ds,\qquad x\in\Ob,\ 0\le t<T.
\end{equation}
By Lemma \ref{lem:layer} (a), we have
\begin{equation}\label{eq:Dest}
|\Dc[f](x,t)|\le C_1\phi(x)\int_0^tK(t-s)e^{-\lambda(t-s)}\|f(\cdot,s)\|_{L^\infty(\Gamma_1)}ds.
\end{equation}

\begin{Definition}\label{def:sol}
Let $T\in(0,\infty]$. We say that a nonnegative function $u\in C(\Ob\times[0,T))$ is a solution of \eqref{E} on $[0,T)$, whenever
\begin{equation}\label{eq:mild}
u(x,t)=(S(t)u_0)(x)+\Dc[\psi u^p](x,t),\qquad (x,t)\in\Ob\times[0,T).
\end{equation}
Also, we say that a nonnegative function $\bar u\in C(\Ob\times[0,T))$ is a supersolution of \eqref{E} on $[0,T)$, whenever $\bar u\ge S(t)u_0+\Dc[\psi\bar u^p]$ on $\Ob\times[0,T)$.
\end{Definition}

Every classical solution of \eqref{E} satisfies \eqref{eq:mild} by Green's formula, so that Definition \ref{def:sol} includes classical solutions.

\begin{Prop}\label{prop:wellposed}
Assume (H1)-(H4). Then the following statements hold.
\begin{enumerate}[(i)]
\item There exist $T^*\in(0,\infty]$ and a unique solution $u$ of \eqref{E} on $[0,T^*)$ which cannot be extended beyond $T^*$. If $T^*<\infty$, then $\limsup_{t\to T^*}\|u(\cdot,t)\|_{L^\infty(\Omega)}=\infty$.
\item If $\bar u$ is a supersolution of \eqref{E} on $[0,T)$, then $u\le\bar u$ on $\Ob\times[0,\min\{T,T^*\})$. In particular, if there is a supersolution on $[0,\infty)$, then $T^*=\infty$.
\item If $\psi$ is locally H\"older continuous, then $u$ is a classical solution for $t>0$.
\end{enumerate}
\end{Prop}

\begin{proof}
(i) We first solve the equation for the trace $v=u|_{\Gamma_1}$, that is,
\[
v=S(t)u_0|_{\Gamma_1}+\Dc[\psi v^p]|_{\Gamma_1},
\]
in the nonnegative cone of $X_T:=C(\Gamma_1\times[0,T])$. By \eqref{eq:Dest} and $\phi\le1$, we have $\|\Dc[f]\|_{X_T}\le C_1(T+2\sqrt T)\|f\|_{X_T}$. The continuity of $\Dc[f]$ follows from \eqref{eq:Dest} applied to the integral over $[t-\varepsilon,t]$ and from the continuity of $G$ on $\Ob\times\Gamma_1\times[\varepsilon,\infty)$ in (G1). Since $v\mapsto\psi v^p$ is locally Lipschitz continuous on the nonnegative cone, the contraction mapping principle gives a unique solution for small $T>0$, where $T$ depends only on upper bounds for $\|u_0\|_{L^\infty(\Omega)}$ and $\psi$. Then \eqref{eq:mild} defines $u$ on $\Ob\times[0,T]$, and $u\in C(\Ob\times[0,T])$ by (G1). The semigroup property gives
\[
u(\cdot,t+\tau)=S(\tau)u(\cdot,t)+\int_t^{t+\tau}\int_{\Gamma_1}G(\cdot,y,t+\tau-s)\psi(s)u(y,s)^pdS(y)ds,
\]
and $u(\cdot,t)=0$ on $\Gamma_2$. Hence the solution can be extended as long as $\|u(\cdot,t)\|_{L^\infty(\Omega)}$ stays bounded, which gives the maximal solution and the blow-up alternative.

(ii) Let $T'<\min\{T,T^*\}$, and put
\[
R:=\max\big\{\|u\|_{L^\infty(\Ob\times[0,T'])},\|\bar u\|_{L^\infty(\Ob\times[0,T'])}\big\},\qquad L:=pR^{p-1}\max_{[0,T']}\psi,\qquad z:=(u-\bar u)^+.
\]
Since $u^p-\bar u^p\le pR^{p-1}(u-\bar u)^+$ on $\Ob\times[0,T']$ and $G\ge0$, we have $u-\bar u\le\Dc[\psi(u^p-\bar u^p)]\le\Dc[Lz]$, which implies $z\le\Dc[Lz]$. By \eqref{eq:Dest} and $K(\tau)\le(1+\sqrt{T'})\tau^{-1/2}$ for $0<\tau\le T'$, the function $\zeta(t):=\|z(\cdot,t)\|_{L^\infty(\Gamma_1)}$ satisfies
\[
\zeta(t)\le LC_1(1+\sqrt{T'})\int_0^t(t-s)^{-1/2}\zeta(s)ds,\qquad 0\le t\le T'.
\]
By the singular Gronwall inequality \cite[Lemma 7.1.1]{He81}, we obtain $\zeta\equiv0$ on $[0,T']$. Hence $z\le\Dc[Lz]=0$, that is, $u\le\bar u$ on $\Ob\times[0,T']$.

(iii) This follows from the standard regularity theory (see \cite{Fr64,Hu11}). We do not use (iii) in this paper.
\end{proof}

\begin{Remark}\label{rem:general}
The same statements hold for \eqref{Ef} when $f$ is locally Lipschitz continuous and nondecreasing, and for the system \eqref{S}, where the solutions are defined by $u=S(t)u_0+\Dc[\psi v^p]$ and $v=S(t)v_0+\Dc[\psi u^q]$. Indeed, the system is cooperative and $p,q\ge1$, so that the above proof works with $\zeta(t):=\|(u-\bar u)^+(\cdot,t)\|_{L^\infty(\Gamma_1)}+\|(v-\bar v)^+(\cdot,t)\|_{L^\infty(\Gamma_1)}$. They also hold for the problem with both interior and boundary sources in Remark \ref{rem:IB}. In this case, we use $\zeta(t):=\|(u-\bar u)^+(\cdot,t)\|_{L^\infty(\Omega)}$ in the proof of (ii) and obtain $\zeta(t)\le C\int_0^t(t-s)^{-1/2}\zeta(s)ds+C\int_0^t\zeta(s)ds$, which again implies $\zeta\equiv0$.
\end{Remark}

\subsection{A comparison lemma with the frozen kernel}

The following lemma converts a Volterra inequality with a nonincreasing kernel into an ordinary differential inequality.

\begin{Lemma}\label{lem:frozen}
Let $0\le t_0<T$, $b>0$, and $c>0$. Let $k$ be a positive, nonincreasing, and integrable function on $(0,T-t_0]$, and let $g$ be a nonnegative and continuous function on $[t_0,T]$. Let $F$ be a nonnegative, continuous, and nondecreasing function on $[0,\infty)$ such that $F>0$ on $[b,\infty)$ and
\[
\Fr(b):=\int_b^\infty\frac{dw}{F(w)}<\infty.
\]
If a nonnegative function $M\in C([t_0,T])$ satisfies
\begin{equation}\label{eq:volterra}
M(t)\ge b+c\int_{t_0}^tk(t-s)g(s)F(M(s))ds,\qquad t\in[t_0,T],
\end{equation}
then
\[
c\int_{t_0}^Tk(T-s)g(s)ds<\Fr(b).
\]
In particular, if $F(w)=w^r$ with $r>1$, then $(r-1)cb^{r-1}\int_{t_0}^Tk(T-s)g(s)ds<1$.
\end{Lemma}

\begin{proof}
Since $k$ is nonincreasing, we have $k(t-s)\ge k(T-s)$ for $t_0\le s<t\le T$. Put
\[
\Phi(t):=c\int_{t_0}^tk(T-s)g(s)F(M(s))ds,\qquad t\in[t_0,T].
\]
Since $M$ is bounded and $k(T-\cdot)\in L^1(t_0,T)$, the function $\Phi$ is absolutely continuous and nondecreasing on $[t_0,T]$ with $\Phi(t_0)=0$. By \eqref{eq:volterra}, we have $M\ge b+\Phi$ on $[t_0,T]$. Since $F$ is nondecreasing, we obtain
\[
\Phi'(t)=ck(T-t)g(t)F(M(t))\ge ck(T-t)g(t)F(b+\Phi(t))
\]
for almost every $t\in(t_0,T)$. The function $\Fr$ is of class $C^1$ on $[b,\infty)$ with $\Fr'=-1/F$, and it is Lipschitz continuous on $[b,b+\Phi(T)]$. Hence $\Fr(b+\Phi(t))$ is absolutely continuous, and its derivative is at most $-ck(T-t)g(t)$ almost everywhere. Integrating it over $[t_0,T]$, we obtain
\[
0<\Fr(b+\Phi(T))\le\Fr(b)-c\int_{t_0}^Tk(T-s)g(s)ds,
\]
which proves the lemma. When $F(w)=w^r$, we have $\Fr(b)=b^{1-r}/(r-1)$.
\end{proof}

\begin{Remark}
In \eqref{eq:volterra}, the kernel $k(t-s)$ depends on the current time $t$. Lemma \ref{lem:frozen} replaces it by the smaller kernel $k(T-s)$, which is frozen at the final time $T$, and the resulting inequality is an ordinary differential inequality. When $k\equiv1$, Lemma \ref{lem:frozen} reduces to the classical comparison argument for separable differential inequalities.
\end{Remark}

\section{The single equation}\label{sec:single}

In this section, we prove Theorem \ref{thm:main} and discuss its consequences.

\subsection{Proof of Theorem \ref{thm:main}}\label{sec:main}

Theorem \ref{thm:main} is a consequence of the following quantitative statements.

\begin{Prop}\label{prop:quant}
Assume (H1)-(H4), and let $u$ be the solution of \eqref{E} with the maximal existence time $T^*$. Let $C_1$ and $c_1$ be the constants in Lemma \ref{lem:layer}.
\begin{enumerate}[(a)]
\item Assume $\Kc^*<\infty$. If $u_0\le\varepsilon\phi$ for some $0<\varepsilon\le\varepsilon_*:=(2^pC_1\Kc^*)^{-1/(p-1)}$, then $T^*=\infty$ and $u(x,t)\le2\varepsilon e^{-\lambda t}\phi(x)$ for all $(x,t)\in\Ob\times[0,\infty)$.
\item Assume that $u_0$ is nontrivial, and put $b:=c_0c(u_0,1)>0$, where $c(u_0,1)$ is the constant in Lemma \ref{lem:layer} (c). Then
\begin{equation}\label{eq:nec}
(p-1)c_1b^{p-1}\int_1^TK(T-s)\psi_1(s)ds<1
\end{equation}
for all $T\in(1,T^*)$.
\item If $u_0\ge\eta\phi$ for some $\eta>0$, then
\begin{equation}\label{eq:large}
(p-1)c_1(c_0\eta)^{p-1}\Kc(T)<1
\end{equation}
for all $T\in(0,T^*)$.
\end{enumerate}
\end{Prop}

\begin{proof}
(a) Put $\bar u(x,t):=2\varepsilon e^{-\lambda t}\phi(x)$. Since $u_0\le\varepsilon\phi$, we have $S(t)u_0\le\varepsilon e^{-\lambda t}\phi$. Also, $\bar u(y,s)^p\le(2\varepsilon)^pe^{-p\lambda s}$ for $y\in\Gamma_1$, since $\phi\le1$. Hence Lemma \ref{lem:layer} (a) gives
\[
\begin{aligned}
\Dc[\psi\bar u^p](x,t)&\le(2\varepsilon)^p\int_0^t\psi(s)e^{-p\lambda s}w(x,t-s)ds\\
&\le(2\varepsilon)^pC_1\phi(x)e^{-\lambda t}\int_0^tK(t-s)\psi(s)e^{-(p-1)\lambda s}ds\le(2\varepsilon)^pC_1\Kc^*e^{-\lambda t}\phi(x).
\end{aligned}
\]
Therefore, we obtain
\[
S(t)u_0+\Dc[\psi\bar u^p]\le\big(\varepsilon+2^pC_1\Kc^*\varepsilon^p\big)e^{-\lambda t}\phi\le2\varepsilon e^{-\lambda t}\phi=\bar u,
\]
since $2^pC_1\Kc^*\varepsilon^{p-1}\le1$. By Proposition \ref{prop:wellposed} (ii), we have $u\le\bar u$ and $T^*=\infty$.

(b) Put $m(t):=\min_{\Gamma_1}u(\cdot,t)$ and $M(t):=e^{\lambda t}m(t)$ for $t\in[0,T^*)$. Then $m$ and $M$ are continuous on $[0,T^*)$. Let $x\in\Gamma_1$ and $1\le t<T^*$. By \eqref{eq:mild}, $G\ge0$, and Lemma \ref{lem:layer} (b) and (c), we obtain
\[
\begin{aligned}
u(x,t)&\ge(S(t)u_0)(x)+\int_1^t\psi(s)m(s)^pw(x,t-s)ds\\
&\ge be^{-\lambda t}+c_1\int_1^tK(t-s)e^{-\lambda(t-s)}\psi(s)m(s)^pds.
\end{aligned}
\]
Taking the minimum over $x\in\Gamma_1$ and multiplying by $e^{\lambda t}$, we obtain from $e^{\lambda s}m(s)^p=e^{-(p-1)\lambda s}M(s)^p$ that
\[
M(t)\ge b+c_1\int_1^tK(t-s)\psi_1(s)M(s)^pds,\qquad 1\le t<T^*.
\]
Then Lemma \ref{lem:frozen} with $k=K$, $g=\psi_1$, $F(w)=w^p$, and $t_0=1$ implies \eqref{eq:nec} for all $T\in(1,T^*)$.

(c) Since $u_0\ge\eta\phi$, we have $S(t)u_0\ge\eta e^{-\lambda t}\phi\ge c_0\eta e^{-\lambda t}$ on $\Gamma_1$ for all $t\ge0$. By the same calculation as in (b), we obtain
\[
M(t)\ge c_0\eta+c_1\int_0^tK(t-s)\psi_1(s)M(s)^pds,\qquad 0\le t<T^*,
\]
and Lemma \ref{lem:frozen} with $t_0=0$ implies \eqref{eq:large}.
\end{proof}

Now, we prove Theorem \ref{thm:main}.

\begin{proof}[Proof of Theorem \ref{thm:main}]
(i) This follows from Proposition \ref{prop:quant} (a) with $\varepsilon=\varepsilon_*$.

(ii) Assume $\Kc^*=\infty$. We suppose, on the contrary, that the solution $u$ of \eqref{E} exists globally for some nontrivial initial data $u_0$. Then \eqref{eq:nec} holds for all $T>1$, which implies
\[
\sup_{T>1}\int_1^TK(T-s)\psi_1(s)ds\le\frac1{(p-1)c_1b^{p-1}}.
\]
For $T\ge2$, we have $K(T-s)\le2$ for $0\le s\le1$, and hence
\[
\Kc(T)\le2\int_0^1\psi_1(s)ds+\frac1{(p-1)c_1b^{p-1}}.
\]
For $0<T\le2$, we have $\Kc(T)\le(T+2\sqrt T)\max_{[0,2]}\psi_1\le6\max_{[0,2]}\psi_1$. Therefore, $\Kc^*<\infty$, which is a contradiction.
\end{proof}

It is worth noting that the above argument works even when $\psi_1\in L^1(0,\infty)$ and only the local condition \eqref{eq:Kato} fails. This is due to the following three facts. First, the lower estimate in Lemma \ref{lem:layer} (b) holds uniformly for all $t>0$ including the singular regime of small time. Second, the kernel is frozen at the final time $T$, so that its singular part remains in the time window near $T$. Third, the lower bound $b$ in \eqref{eq:nec} is uniform in time.

Next, we show that the condition $\Kc^*<\infty$ is equivalent to the integrability of $\psi_1$ and the local condition \eqref{eq:Kato}.

\begin{Prop}\label{prop:equiv}
Let $\psi$ be a nonnegative and continuous function on $[0,\infty)$. Then $\Kc^*<\infty$ if and only if $\psi_1\in L^1(0,\infty)$ and \eqref{eq:Kato} holds. Moreover, \eqref{eq:Kato} holds if $\sup_{t\ge1}\|\psi_1\|_{L^q(t-1,t)}<\infty$ for some $q\in(2,\infty]$. Also, \eqref{eq:Kato} holds if $\psi_1\in L^1(0,\infty)$ and $\psi_1$ is nonincreasing on $[t_1,\infty)$ for some $t_1\ge0$.
\end{Prop}

\begin{proof}
First, we show the equivalence. Since $K\ge1$, we have $\Kc(T)\ge\int_0^T\psi_1(s)ds$. Also, for $T\ge1$, we have $\Kc(T)\ge\int_{T-1}^T(T-s)^{-1/2}\psi_1(s)ds$. Hence $\Kc^*<\infty$ implies $\psi_1\in L^1(0,\infty)$ and \eqref{eq:Kato}. Conversely, assume $\psi_1\in L^1(0,\infty)$ and \eqref{eq:Kato}. If $T\ge1$, then
\[
\Kc(T)=\int_0^T\psi_1(s)ds+\int_{T-1}^T\frac{\psi_1(s)}{\sqrt{T-s}}ds+\int_0^{T-1}\frac{\psi_1(s)}{\sqrt{T-s}}ds\le2\|\psi_1\|_{L^1(0,\infty)}+\Kloc.
\]
If $0<T<1$, then $\Kc(T)\le(T+2\sqrt T)\max_{[0,1]}\psi_1\le3\max_{[0,1]}\psi_1$. Hence $\Kc^*<\infty$.

Next, assume $\sup_{t\ge1}\|\psi_1\|_{L^q(t-1,t)}<\infty$ for some $q\in(2,\infty]$, and let $q'$ be the conjugate exponent of $q$. Since $q'<2$, H\"older's inequality gives
\[
\int_{t-1}^t\frac{\psi_1(s)}{\sqrt{t-s}}ds\le\|\tau^{-1/2}\|_{L^{q'}(0,1)}\|\psi_1\|_{L^q(t-1,t)},\qquad t\ge1,
\]
where the right-hand side is bounded uniformly in $t\ge1$. Finally, assume $\psi_1\in L^1(0,\infty)$ and that $\psi_1$ is nonincreasing on $[t_1,\infty)$. Then $\psi_1(t)\le\int_{t-1}^t\psi_1(s)ds\le\|\psi_1\|_{L^1(0,\infty)}$ for $t\ge t_1+1$, so that $\psi_1$ is bounded on $[0,\infty)$. Hence \eqref{eq:Kato} holds by the previous case with $q=\infty$.
\end{proof}

We close this section with some remarks.

\begin{Remark}\label{rem:supnorm}
In Theorem \ref{thm:main} (i), the condition $u_0\le\varepsilon_*\phi$ can be replaced by $\|u_0\|_{L^\infty(\Omega)}\le\delta$ for some small $\delta>0$. Indeed, let $\|u_0\|_{L^\infty(\Omega)}\le\delta$ with $3\cdot2^pC_1\delta^{p-1}\max_{[0,1]}\psi\le1$. Then \eqref{eq:Dest} shows that the constant function $2\delta$ is a supersolution of \eqref{E} on $[0,1]$, and hence $u\le2\delta$ on $\Ob\times[0,1]$ by Proposition \ref{prop:wellposed} (ii). By (G5), the function $S(1)1$ belongs to $C^1(\Ob)$ and vanishes on $\Gamma_2$. Since $\partial_n\phi<0$ on $\Gamma_2$, the argument in the proof of Lemma \ref{lem:layer} (c) shows that $S(1)1\le C_2\phi$ for some $C_2>0$. Therefore, we obtain from \eqref{eq:Dest} that
\[
u(\cdot,1)=S(1)u_0+\Dc[\psi u^p](\cdot,1)\le\big(C_2\delta+3C_1(2\delta)^p\max_{[0,1]}\psi\big)\phi\le(C_2+1)\delta\phi.
\]
The function $u(\cdot,t+1)$ is the solution of \eqref{E} with $\psi$ and $u_0$ replaced by $\psi(\cdot+1)$ and $u(\cdot,1)$, and the functional $\Kc^*$ for $\psi(\cdot+1)$ is at most $e^{(p-1)\lambda}\Kc^*$. Hence Theorem \ref{thm:main} (i) applies to $u(\cdot,t+1)$ when $\delta$ is sufficiently small.
\end{Remark}

\begin{Remark}\label{rem:neumann}
When $\lambda=0$, that is, $\theta=0$ and $\Gamma_2=\emptyset$, the sufficiency part of Theorem \ref{thm:main} and the blow-up under $\int_0^\infty\psi(t)dt=\infty$ are contained in \cite{GG20}. In \cite[Remark 3.2]{GG20}, it was pointed out that the local condition is necessary for the existence of nontrivial bounded global solutions, and similar remarks for nonlocal boundary conditions can be found in \cite{G17,GK16}. For the boundary condition in \eqref{E}, Theorem \ref{thm:main} (ii) confirms the remark in \cite{GG20} for $g(u)=u^p$ and strengthens it, since it also excludes global solutions which are unbounded as $t\to\infty$. By Theorem \ref{thm:f} and Remark \ref{rem:IB}, the same holds for convex $g$ satisfying (F2) and in the presence of the interior source $\psi_I(t)u^r$. Our results do not cover the nonlocal problems in \cite{G17,GK16}.
\end{Remark}

\begin{Remark}\label{rem:L2}
The exponent $q>2$ in Proposition \ref{prop:equiv} cannot be replaced by $q=2$. Indeed, put $h(\tau):=\tau^{-1/2}(\log(1/\tau))^{-1}$ for $0<\tau<1$, and for $k\ge2$, put $a_k:=k^{-2}$ and $\varepsilon_k:=\exp(-e^{k^3})$. Let $h_k$ be a continuous function on $\R$ such that $0\le h_k\le h$, $h_k=h$ on $[\varepsilon_k,1/4]$, and $h_k=0$ outside $[\varepsilon_k/2,1/2]$. Define
\[
\psi_1(t):=\sum_{k=2}^\infty a_kh_k(k-t),\qquad \psi(t):=e^{(p-1)\lambda t}\psi_1(t).
\]
The supports of the summands are disjoint, so that $\psi$ is continuous. Since
\[
\int_0^{1/2}h(\tau)d\tau<\infty,\qquad \int_0^{1/2}h(\tau)^2d\tau=\frac1{\log2},
\]
we have $\psi_1\in L^1(0,\infty)$, and the norms $\|\psi_1\|_{L^2(t-1,t)}$ are bounded uniformly in $t\ge1$. On the other hand,
\[
\int_{k-1}^k\frac{\psi_1(s)}{\sqrt{k-s}}ds\ge a_k\int_{\varepsilon_k}^{1/4}\frac{d\tau}{\tau\log(1/\tau)}=a_k\big(k^3-\log\log4\big)\to\infty
\]
as $k\to\infty$. Hence $\Kloc=\infty$, and every nontrivial solution of \eqref{E} with this $\psi$ blows up in finite time.
\end{Remark}

\subsection{Interior sources, weights, and the blow-up time}\label{sec:cons}

In this subsection, we discuss some consequences of Theorem \ref{thm:main}. First, we give an example which shows that the local condition \eqref{eq:Kato} has no counterpart for interior sources.

\begin{example}\label{ex:spike}
Let $\Lambda(r):=4\min\{r,1-r\}$ for $0\le r\le1$ and $\Lambda(r):=0$ otherwise, so that $\int_\R\Lambda(r)dr=1$ and $0\le\Lambda\le2$. For $k\ge2$, put $\ell_k:=k^{-6}$ and $\eta_k(t):=\ell_k^{-1}\Lambda\big((t-k+\ell_k)/\ell_k\big)$. We define
\[
\psi_1(t):=\sum_{k=2}^\infty k^{-2}\eta_k(t),\qquad \psi(t):=e^{(p-1)\lambda t}\psi_1(t).
\]
The supports $[k-\ell_k,k]$ of $\eta_k$ are disjoint, so that $\psi$ is continuous, and $\int_0^\infty\psi_1(t)dt=\sum_{k\ge2}k^{-2}<\infty$. On the other hand, since $(k-s)^{-1/2}\ge\ell_k^{-1/2}$ for $s\in[k-\ell_k,k]$, we have
\[
\int_{k-1}^k\frac{\psi_1(s)}{\sqrt{k-s}}ds\ge k^{-2}\ell_k^{-1/2}\int_\R\eta_k(s)ds=k\to\infty
\]
as $k\to\infty$. Hence $\Kloc=\infty$, and every nontrivial solution of \eqref{E} blows up in finite time by Theorem \ref{thm:main} (ii) and Proposition \ref{prop:equiv}.

Now, we consider the interior source problem $u_t=\Delta u+\psi(t)u^p$ in $\Omega$ with $\partial_nu+\theta u=0$ on $\Gamma_1$ and $u=0$ on $\Gamma_2$, whose solutions are defined by $u(t)=S(t)u_0+\int_0^tS(t-s)[\psi(s)u(s)^p]ds$. If $u_0\le\varepsilon\phi$ and $2^p\varepsilon^{p-1}\int_0^\infty\psi_1(t)dt\le1$, then $\bar u:=2\varepsilon e^{-\lambda t}\phi$ is a supersolution of this problem. Indeed, $\phi^p\le\phi$ gives
\[
\int_0^tS(t-s)[\psi(s)\bar u(s)^p]ds\le(2\varepsilon)^p\int_0^t\psi(s)e^{-p\lambda s}S(t-s)\phi\,ds=(2\varepsilon)^pe^{-\lambda t}\phi\int_0^t\psi_1(s)ds\le\varepsilon e^{-\lambda t}\phi.
\]
Therefore, the interior source problem has global solutions for sufficiently small data (see also \cite{CH24}), while every nontrivial solution of \eqref{E} blows up in finite time.
\end{example}

The difference in Example \ref{ex:spike} comes from the boundary layer. For the heat equation on the half line $(0,\infty)$ with the flux $-u_x(0,t)=g(t)$ and zero initial data, the boundary value is given by
\[
u(0,t)=\frac1{\sqrt\pi}\int_0^t\frac{g(s)}{\sqrt{t-s}}ds.
\]
Hence a pulse of the flux with width $h$ and total mass $I$ raises the boundary value by an amount of order $Ih^{-1/2}$, while an interior source with the same total mass raises the solution by an amount of order $I$. By Theorem \ref{thm:main}, this effect of the boundary layer leads to blow-up in finite time whenever the local condition \eqref{eq:Kato} fails.

Next, we consider power-exponential weights.

\begin{Cor}\label{cor:weight}
Assume (H1), (H2), and (H4), let $p>1$, and let $\psi(t)=e^{\gamma t}(1+t)^\sigma$ with $\gamma,\sigma\in\R$.
\begin{enumerate}[(i)]
\item If $\gamma<(p-1)\lambda$, then there is a global solution to \eqref{E} for sufficiently small data.
\item If $\gamma>(p-1)\lambda$, then every solution of \eqref{E} with nontrivial initial data blows up in finite time.
\item If $\gamma=(p-1)\lambda$, then there is a global solution to \eqref{E} for sufficiently small data if and only if $\sigma<-1$. Otherwise, every solution of \eqref{E} with nontrivial initial data blows up in finite time.
\end{enumerate}
In particular, if $\lambda>0$ and $\psi(t)=e^{\gamma t}$ with $\gamma>0$, then the critical exponent is $p^*=1+\gamma/\lambda$, and every solution of \eqref{E} with nontrivial initial data blows up in finite time when $p=p^*$.
\end{Cor}

\begin{proof}
Since $\psi_1(t)=e^{(\gamma-(p-1)\lambda)t}(1+t)^\sigma$, we have $\psi_1\in L^1(0,\infty)$ if and only if either $\gamma<(p-1)\lambda$, or $\gamma=(p-1)\lambda$ and $\sigma<-1$. In these cases, $\psi_1$ is nonincreasing on $[t_1,\infty)$ for some $t_1\ge0$, and Proposition \ref{prop:equiv} gives $\Kc^*<\infty$. Otherwise, we have $\psi_1\notin L^1(0,\infty)$, and hence $\Kc^*=\infty$. Therefore, the conclusion follows from Theorem \ref{thm:main}.
\end{proof}

By \eqref{eq:Rayleigh}, the principal eigenvalue $\lambda$ is nondecreasing in $\theta$. Hence stronger linear cooling on $\Gamma_1$ allows faster growth of $\psi$. When $\lambda=0$, Corollary \ref{cor:weight} says that there is a global solution to \eqref{E} with $\psi(t)=(1+t)^\sigma$ for sufficiently small data if and only if $\sigma<-1$.

Next, we give two-sided estimates of the blow-up time in terms of the functional $\Kc$. Since $\Kc$ is not monotone in general, we use $\bar\Kc(T):=\sup_{0<t\le T}\Kc(t)$ for the lower estimate.

\begin{Cor}\label{cor:time}
Assume (H1)-(H4), and let $u_0$ satisfy $\eta_1\phi\le u_0\le\eta_2\phi$ for some $0<\eta_1\le\eta_2$. Then the maximal existence time $T^*$ of the solution of \eqref{E} satisfies $T_-\le T^*\le T_+$, where
\[
T_+:=\inf\Big\{T>0\ \Big|\ \Kc(T)\ge\frac1{(p-1)c_1(c_0\eta_1)^{p-1}}\Big\},\qquad T_-:=\sup\Big\{T>0\ \Big|\ \bar\Kc(T)\le\frac1{2^pC_1\eta_2^{p-1}}\Big\}.
\]
\end{Cor}

\begin{proof}
Since $\Kc(T)=\int_0^TK(\tau)\psi_1(T-\tau)d\tau$, $K$ is locally integrable on $[0,\infty)$, and $\psi_1$ is continuous, the function $\Kc$ is continuous on $(0,\infty)$. Also, $\Kc(T)\le(T+2\sqrt T)\max_{[0,1]}\psi_1\to0$ as $T\to0$. Hence the set in the definition of $T_+$ is closed in $(0,\infty)$ and bounded away from $0$. Therefore, if $T_+<\infty$, then $T_+>0$ and $(p-1)c_1(c_0\eta_1)^{p-1}\Kc(T_+)\ge1$, and Proposition \ref{prop:quant} (c) implies $T^*\le T_+$. Next, let $T>0$ satisfy $2^pC_1\eta_2^{p-1}\bar\Kc(T)\le1$. Then the calculation in the proof of Proposition \ref{prop:quant} (a) with $\varepsilon=\eta_2$ shows that $2\eta_2e^{-\lambda t}\phi$ is a supersolution of \eqref{E} on $[0,T]$. By Proposition \ref{prop:wellposed} (ii), $u$ is bounded on $\Ob\times[0,\min\{T,T^*\})$, and the blow-up alternative implies $T^*>T$. Taking the supremum over such $T$, we obtain $T^*\ge T_-$. Note that $T_->0$, since $\bar\Kc(T)\to0$ as $T\to0$.
\end{proof}

For example, let $\theta=0$, $\Gamma_2=\emptyset$, and $\psi\equiv\psi_0$ for a constant $\psi_0>0$. Then $\lambda=0$, $\phi\equiv1$, $c_0=1$, and $\Kc(T)=\psi_0(T+2\sqrt T)$. Hence, if $\eta\le u_0\le C\eta$ for some constant $C\ge1$, then Corollary \ref{cor:time} shows that $T^*$ is comparable to $(\psi_0\eta^{p-1})^{-1}$ for small $\eta$ and to $(\psi_0\eta^{p-1})^{-2}$ for large $\eta$. The latter scale is determined by the boundary layer, and it is consistent with the blow-up rate $(T^*-t)^{-1/(2(p-1))}$ obtained in \cite{HY94}.

Finally, we remark that the same method applies to the problem with both interior and boundary sources.

\begin{Remark}\label{rem:IB}
Let $p,r>1$, and let $\psi_I$ and $\psi_B$ be nonnegative and continuous functions on $[0,\infty)$. Consider the problem
\[
\begin{cases}
u_t=\Delta u+\psi_I(t)u^r, & (x,t)\in\Omega\times(0,\infty),\\
\partial_nu+\theta u=\psi_B(t)u^p, & (x,t)\in\Gamma_1\times(0,\infty),\\
u=0, & (x,t)\in\Gamma_2\times(0,\infty),
\end{cases}
\]
whose solutions are defined by
\[
u(t)=S(t)u_0+\int_0^tS(t-s)[\psi_I(s)u(s)^r]ds+\Dc[\psi_Bu^p](t).
\]
Put $A_I:=\int_0^\infty\psi_I(t)e^{-(r-1)\lambda t}dt$, and let $\Kc_B^*$ be the functional $\Kc^*$ with $\psi$ replaced by $\psi_B$. Then there is a global solution for sufficiently small data if and only if $A_I<\infty$ and $\Kc_B^*<\infty$, and every nontrivial solution blows up in finite time otherwise. Indeed, if $A_I<\infty$ and $\Kc_B^*<\infty$, then $2\varepsilon e^{-\lambda t}\phi$ is a supersolution for small $\varepsilon>0$, since $\phi^r\le\phi$ gives
\[
\int_0^tS(t-s)\big[\psi_I(s)(2\varepsilon e^{-\lambda s}\phi)^r\big]ds\le(2\varepsilon)^rA_Ie^{-\lambda t}\phi,
\]
and the boundary term is estimated as in the proof of Proposition \ref{prop:quant} (a). If $\Kc_B^*=\infty$, then the proofs of Proposition \ref{prop:quant} (b) and Theorem \ref{thm:main} (ii) work without any change, since the interior term is nonnegative. If $A_I=\infty$, put $\tilde\phi:=\phi/\int_\Omega\phi\,dx$ and $Z(t):=e^{\lambda t}\int_\Omega u(x,t)\tilde\phi(x)dx$. By the symmetry of $G$, the nonnegativity of the boundary term, and Jensen's inequality, we obtain
\[
Z(t)\ge Z(0)+\int_0^t\psi_I(s)e^{-(r-1)\lambda s}Z(s)^rds,\qquad 0\le t<T^*,
\]
and Lemma \ref{lem:frozen} with $k\equiv1$ gives $(r-1)Z(0)^{r-1}\int_0^T\psi_I(s)e^{-(r-1)\lambda s}ds<1$ for all $T\in(0,T^*)$. Since $Z(0)>0$, we conclude that $T^*<\infty$. When $\lambda=0$, this result overlaps with the results in \cite{GG20}. However, the Robin and mixed boundary conditions and the blow-up caused by the failure of the local condition for $\psi_B$ are not treated in \cite{GG20}.
\end{Remark}

\subsection{General nonlinearities}\label{sec:f}

In this subsection, we extend Theorem \ref{thm:main} to the problem
\begin{equation}\tag{E$_f$}\label{Ef}
\begin{cases}
u_t(x,t)=\Delta u(x,t), & (x,t)\in\Omega\times(0,\infty),\\
\partial_n u(x,t)+\theta u(x,t)=\psi(t)f(u(x,t)), & (x,t)\in\Gamma_1\times(0,\infty),\\
u(x,t)=0, & (x,t)\in\Gamma_2\times(0,\infty),\\
u(x,0)=u_0(x)\ge0, & x\in\Omega,
\end{cases}
\end{equation}
under the following conditions on $f$, which are the same as those in \cite{CH24}.
\begin{enumerate}[(F1)]
\item $f\in C([0,\infty))$ is convex and locally Lipschitz continuous, $f(0)=0$, and $f(u)>0$ for $u>0$.
\item $\displaystyle\int_1^\infty\frac{ds}{f_m(s)}<\infty$, where $\displaystyle f_m(u):=\inf_{0<\alpha<1}\frac{f(\alpha u)}{f(\alpha)}$ for $u\ge0$.
\end{enumerate}
For $\varepsilon\in(0,1)$, we define
\begin{equation}\label{eq:Kf}
g_\varepsilon(s):=\psi(s)\frac{f(\varepsilon e^{-\lambda s})}{\varepsilon e^{-\lambda s}}\quad(s\ge0),\qquad \Kc_f(\varepsilon):=\sup_{T>0}\int_0^TK(T-s)g_\varepsilon(s)ds.
\end{equation}

\begin{Theorem}\label{thm:f}
Assume (H1), (H2), (H4), (F1), and (F2), and let $\psi$ be a nonnegative and continuous function on $[0,\infty)$.
\begin{enumerate}[(i)]
\item If $\Kc_f(\varepsilon)<\infty$ for some $\varepsilon\in(0,1)$, then there is a global solution to \eqref{Ef} for sufficiently small data.
\item If $\Kc_f(\varepsilon)=\infty$ for all $\varepsilon\in(0,1)$, then every solution of \eqref{Ef} with nontrivial initial data blows up in finite time.
\end{enumerate}
\end{Theorem}

When $f(u)=u^p$, we have $g_\varepsilon=\varepsilon^{p-1}\psi_1$, and Theorem \ref{thm:f} reduces to Theorem \ref{thm:main}. When $\lambda=0$, we have $g_\varepsilon=\psi f(\varepsilon)/\varepsilon$, so that the criterion does not depend on $f$, which is consistent with \cite{GG20}. When $\lambda>0$, the behavior of $f$ near zero enters the criterion as in \cite{CH24}.

To prove Theorem \ref{thm:f}, we note that (F1) implies that $f$ and $f(u)/u$ are nondecreasing on $(0,\infty)$. Indeed, for $0<a<b$, the convexity of $f$ and $f(0)=0$ give $f(a)\le(a/b)f(b)$, which implies $f(a)/a\le f(b)/b$ and $f(a)\le f(b)$. Consequently, $g_\varepsilon$ in \eqref{eq:Kf} is nondecreasing in $\varepsilon$, and so is $\Kc_f$. Also, the function $f_m$ in (F2) is nondecreasing, and $f_m(u)\ge u$ for $u\ge1$, since $f(\alpha u)/(\alpha u)\ge f(\alpha)/\alpha$.

We use the majorant
\[
f_M(u):=\sup_{0<\alpha<1}\frac{f(\alpha u)}{f(\alpha)},\qquad u\ge0.
\]
The following lemma shows that (F2) implies a superlinearity of $f_M$ at the origin.

\begin{Lemma}\label{lem:fM}
Assume (F1) and (F2). Then $f_M(\eta)\le\eta$ for $0\le\eta\le1$, and
\[
\lim_{\eta\to0^+}\frac{f_M(\eta)}{\eta}=0.
\]
\end{Lemma}

\begin{proof}
For $0\le\eta\le1$ and $0<\alpha<1$, the convexity of $f$ and $f(0)=0$ give $f(\alpha\eta)\le\eta f(\alpha)$, which implies $f_M(\eta)\le\eta$. We suppose, on the contrary, that $\limsup_{\eta\to0^+}f_M(\eta)/\eta>0$. Then there exist $c>0$, a sequence $\eta_k\in(0,1/2]$ with $\eta_k\to0$, and $\alpha_k\in(0,1)$ such that $f(\alpha_k\eta_k)\ge c\eta_kf(\alpha_k)$. Put $A_k:=\alpha_k\eta_k\in(0,1)$. For $1\le u\le1/\eta_k$, the point $A_ku$ lies in $[A_k,\alpha_k]$, and the convexity of $f$ gives
\[
f(A_ku)\le f(A_k)+\frac{(u-1)\eta_k}{1-\eta_k}\big(f(\alpha_k)-f(A_k)\big)\le f(A_k)\Big(1+\frac{(u-1)\eta_k}{1-\eta_k}\cdot\frac{1}{c\eta_k}\Big).
\]
Hence $f_m(u)\le f(A_ku)/f(A_k)\le1+2(u-1)/c$ for $1\le u\le1/\eta_k$. Since $\eta_k\to0$, this holds for all $u\ge1$, and hence $\int_1^\infty ds/f_m(s)=\infty$, which contradicts (F2).
\end{proof}

\begin{proof}[Proof of Theorem \ref{thm:f}]
(i) Fix $\varepsilon\in(0,1)$ with $\Kc_f(\varepsilon)<\infty$. By Lemma \ref{lem:fM}, we can choose $\eta\in(0,1]$ such that $C_1f_M(\eta)\Kc_f(\varepsilon)\le\eta/2$. Put $\delta:=\varepsilon\eta$ and $\bar u(x,t):=\delta e^{-\lambda t}\phi(x)$, and let $u_0\le(\delta/2)\phi$. For $y\in\Gamma_1$ and $s\ge0$, we have $\bar u(y,s)\le\eta\cdot\varepsilon e^{-\lambda s}$ with $\varepsilon e^{-\lambda s}\in(0,1)$. Hence the monotonicity of $f$ and the definition of $f_M$ give $f(\bar u(y,s))\le f_M(\eta)f(\varepsilon e^{-\lambda s})$. Since $\psi(s)f(\varepsilon e^{-\lambda s})=\varepsilon e^{-\lambda s}g_\varepsilon(s)$, Lemma \ref{lem:layer} (a) implies that
\[
\begin{aligned}
\Dc[\psi f(\bar u)](x,t)&\le f_M(\eta)C_1\phi(x)\int_0^tK(t-s)e^{-\lambda(t-s)}\psi(s)f(\varepsilon e^{-\lambda s})ds\\
&=\varepsilon f_M(\eta)C_1e^{-\lambda t}\phi(x)\int_0^tK(t-s)g_\varepsilon(s)ds\le\varepsilon C_1f_M(\eta)\Kc_f(\varepsilon)e^{-\lambda t}\phi(x)\le\frac\delta2e^{-\lambda t}\phi(x).
\end{aligned}
\]
Since $S(t)u_0\le(\delta/2)e^{-\lambda t}\phi$, the function $\bar u$ is a supersolution of \eqref{Ef} on $[0,\infty)$. By Remark \ref{rem:general}, the solution exists globally.

(ii) Let $u_0$ be nontrivial, and let $b$, $m$, and $M$ be as in the proof of Proposition \ref{prop:quant} (b). Since $f$ is nondecreasing, the same calculation as in the proof of Proposition \ref{prop:quant} (b) gives
\[
M(t)\ge b+c_1\int_1^tK(t-s)e^{\lambda s}\psi(s)f\big(e^{-\lambda s}M(s)\big)ds,\qquad 1\le t<T^*.
\]
Fix $\varepsilon\in(0,\min\{1,b/2\})$. For each $s\ge1$, put $\alpha:=\varepsilon e^{-\lambda s}\in(0,1)$. By the definition of $f_m$, we have
\[
f\big(e^{-\lambda s}M(s)\big)=f\big(\alpha M(s)/\varepsilon\big)\ge f(\alpha)f_m\big(M(s)/\varepsilon\big),
\]
and hence $e^{\lambda s}\psi(s)f(e^{-\lambda s}M(s))\ge\varepsilon g_\varepsilon(s)f_m(M(s)/\varepsilon)$. Therefore, $Z:=M/\varepsilon$ satisfies
\[
Z(t)\ge\frac b\varepsilon+c_1\int_1^tK(t-s)g_\varepsilon(s)f_m(Z(s))ds,\qquad 1\le t<T^*.
\]
Since $f_m$ is only upper semicontinuous in general, we replace it by a continuous minorant. We extend $f_m$ by zero on $(-\infty,0)$ and put $\tilde F(w):=\int_{w-1}^wf_m(r)dr$ for $w\ge0$. Then $\tilde F$ is continuous and nondecreasing, and $\tilde F\le f_m$ on $[0,\infty)$. Also, $\tilde F(w)\ge f_m(w-1)\ge1$ for $w\ge2$, and
\[
\int_2^\infty\frac{dw}{\tilde F(w)}\le\int_2^\infty\frac{dw}{f_m(w-1)}=\int_1^\infty\frac{dr}{f_m(r)}<\infty.
\]
Since $b/\varepsilon>2$, Lemma \ref{lem:frozen} with $k=K$, $g=g_\varepsilon$, and $F=\tilde F$ implies that
\[
c_1\int_1^TK(T-s)g_\varepsilon(s)ds<\int_{b/\varepsilon}^\infty\frac{dw}{\tilde F(w)}<\infty
\]
for all $T\in(1,T^*)$. If $T^*=\infty$, then the same argument as in the proof of Theorem \ref{thm:main} (ii) shows that $\Kc_f(\varepsilon)<\infty$. Here, we use $g_\varepsilon(s)\le\psi(s)f(\varepsilon)/\varepsilon$ for $0\le s\le1$, which follows from the monotonicity of $f(u)/u$. This contradicts the assumption of (ii), and hence $T^*<\infty$.
\end{proof}

\begin{Remark}
The hypotheses of (i) and (ii) in Theorem \ref{thm:f} are the negations of each other, and the monotonicity of $\Kc_f$ shows that the hypothesis of (i) is equivalent to $\Kc_f(\varepsilon)<\infty$ for all sufficiently small $\varepsilon>0$. Hence Theorem \ref{thm:f} gives a dichotomy under the same conditions on $f$ as in \cite{CH24}. The proof of (i) uses $\lim_{\eta\to0^+}f_M(\eta)/\eta=0$. By Lemma \ref{lem:fM}, this is a consequence of (F1) and (F2), and hence no additional condition on $f$ is needed.
\end{Remark}

\section{Systems coupled through the boundary}\label{sec:sys}

In this section, we deal with the system \eqref{S} with $p\ge q\ge1$ and $pq>1$. The solutions of \eqref{S} are defined by
\[
u=S(t)u_0+\Dc[\psi v^p],\qquad v=S(t)v_0+\Dc[\psi u^q],
\]
and Proposition \ref{prop:wellposed} holds for \eqref{S} by Remark \ref{rem:general}. Throughout this section, we use the notation
\[
a(t):=\psi(t)e^{-(p-1)\lambda t},\qquad \beta(t):=\psi(t)e^{-(q-1)\lambda t},\qquad t\ge0.
\]
By direct calculation, we have $c^*+p\kappa=(p-1)\lambda$ and $c^*-\kappa=(q-1)\lambda$, and hence
\begin{equation}\label{eq:abhat}
a(t)=\hpsi(t)e^{-p\kappa t},\qquad \beta(t)=\hpsi(t)e^{\kappa t}.
\end{equation}

\subsection{A sufficient condition and the case $p=q$}

First, we give a sufficient condition for the existence of global solutions, which holds for all $\lambda\ge0$.

\begin{Prop}\label{prop:J}
Assume (H1)-(H3) and let $p\ge q\ge1$ with $pq>1$. Put
\[
B(t):=\int_0^tK(t-s)\beta(s)ds,\qquad \Jc(t):=\int_0^tK(t-s)a(s)(1+B(s))^pds,\qquad \Jc^*:=\sup_{t>0}\Jc(t).
\]
If $\Jc^*<\infty$, then there exists $\varepsilon_0>0$ such that, for each $\varepsilon\in(0,\varepsilon_0]$, the solution of \eqref{S} with $(u_0,v_0)\le(\varepsilon\phi,\varepsilon\phi)$ exists globally and satisfies
\[
u(x,t)\le2\varepsilon e^{-\lambda t}\phi(x),\qquad v(x,t)\le\big(\varepsilon+C_1(2\varepsilon)^qB(t)\big)e^{-\lambda t}\phi(x),\qquad (x,t)\in\Ob\times[0,\infty).
\]
\end{Prop}

\begin{proof}
Put $\bar u:=2\varepsilon e^{-\lambda t}\phi$ and $\bar v:=(\varepsilon+C_1(2\varepsilon)^qB(t))e^{-\lambda t}\phi$. Since $\bar u(y,s)^q\le(2\varepsilon)^qe^{-q\lambda s}$ for $y\in\Gamma_1$, \eqref{eq:Dest} gives
\[
\Dc[\psi\bar u^q](x,t)\le C_1(2\varepsilon)^q\phi(x)e^{-\lambda t}\int_0^tK(t-s)\beta(s)ds=C_1(2\varepsilon)^qB(t)e^{-\lambda t}\phi(x),
\]
and hence $\bar v\ge S(t)v_0+\Dc[\psi\bar u^q]$. Also, $\bar v(y,s)\le\max\{\varepsilon,C_1(2\varepsilon)^q\}(1+B(s))e^{-\lambda s}$ for $y\in\Gamma_1$, and hence
\[
\Dc[\psi\bar v^p](x,t)\le C_1\max\{\varepsilon,C_1(2\varepsilon)^q\}^p\Jc(t)e^{-\lambda t}\phi(x)\le C_1\big(\varepsilon^p+C_1^p(2\varepsilon)^{pq}\big)\Jc^*e^{-\lambda t}\phi(x).
\]
Since $p>1$ and $pq>1$, we can choose $\varepsilon_0>0$ such that $C_1\Jc^*(\varepsilon^{p-1}+C_1^p2^{pq}\varepsilon^{pq-1})\le1$ for $0<\varepsilon\le\varepsilon_0$. Then $\bar u\ge S(t)u_0+\Dc[\psi\bar v^p]$. Therefore, $(\bar u,\bar v)$ is a supersolution of \eqref{S} on $[0,\infty)$, and the comparison principle completes the proof.
\end{proof}

Now, we prove Theorem \ref{thm:sys} (i).

\begin{proof}[Proof of Theorem \ref{thm:sys} (i)]
Since $p=q$, we have $a=\beta=\psi_1$. First, assume $\Kc^*<\infty$ and let $(u_0,v_0)\le(\varepsilon\phi,\varepsilon\phi)$ with $2^pC_1\varepsilon^{p-1}\Kc^*\le1$. Then the calculation in the proof of Proposition \ref{prop:quant} (a) shows that $(2\varepsilon e^{-\lambda t}\phi,2\varepsilon e^{-\lambda t}\phi)$ is a supersolution of \eqref{S} on $[0,\infty)$, and hence the solution exists globally.

Next, assume $\Kc^*=\infty$ and let $(u_0,v_0)\not\equiv(0,0)$. Put $X(t):=e^{\lambda t}\min_{\Gamma_1}u(\cdot,t)$ and $Y(t):=e^{\lambda t}\min_{\Gamma_1}v(\cdot,t)$. Also, put $b_u:=c_0c(u_0,1)$ if $u_0\not\equiv0$ and $b_u:=0$ otherwise, and define $b_v$ in the same way. Then $b:=b_u+b_v>0$. As in the proof of Proposition \ref{prop:quant} (b), we obtain
\begin{equation}\label{eq:XY}
X(t)\ge b_u+c_1\int_1^tK(t-s)a(s)Y(s)^pds,\qquad Y(t)\ge b_v+c_1\int_1^tK(t-s)\beta(s)X(s)^qds
\end{equation}
for $1\le t<T^*$. Note that \eqref{eq:XY} holds for general $p\ge q\ge1$. Since $p=q$ and $X^p+Y^p\ge2^{1-p}(X+Y)^p$, the function $W:=X+Y$ satisfies
\[
W(t)\ge b+2^{1-p}c_1\int_1^tK(t-s)\psi_1(s)W(s)^pds,\qquad 1\le t<T^*.
\]
Then the argument in the proofs of Proposition \ref{prop:quant} (b) and Theorem \ref{thm:main} (ii), with $c_1$ replaced by $2^{1-p}c_1$, shows that $T^*<\infty$.
\end{proof}

\subsection{The case $p>q$}

For the case $p>q$, we need the following two lemmas.

\begin{Lemma}\label{lem:Lp1}
Assume $\lambda>0$ and $p>q\ge1$. If $\hpsi\in L^{p+1}(0,\infty)$, then $\Jc^*<\infty$.
\end{Lemma}

\begin{proof}
Since $\lambda>0$ and $p>q$, we have $\kappa>0$. Put $k(\tau):=K(\tau)e^{-\kappa\tau}$ for $\tau>0$. Then $k\in L^1(0,\infty)\cap L^{(p+1)/p}(0,\infty)$, where the latter follows from $(p+1)/p<2$. By \eqref{eq:abhat}, we have
\[
e^{-\kappa s}B(s)=\int_0^sK(s-r)e^{-\kappa(s-r)}\hpsi(r)dr=(k*\hpsi)(s),
\]
and hence
\begin{equation}\label{eq:aB}
a(s)(1+B(s))^p=\hpsi(s)H(s),\qquad H(s):=\big(e^{-\kappa s}+(k*\hpsi)(s)\big)^p.
\end{equation}
By H\"older's inequality, $\|k*\hpsi\|_{L^\infty(0,\infty)}\le\|k\|_{L^{(p+1)/p}(0,\infty)}\|\hpsi\|_{L^{p+1}(0,\infty)}$, so that $H$ is bounded. Splitting the integral into $[\max\{t-1,0\},t]$ and $[0,\max\{t-1,0\}]$, we obtain
\[
\Jc(t)=\int_0^tK(t-s)\hpsi(s)H(s)ds\le2\int_0^\infty\hpsi(s)H(s)ds+\|H\|_{L^\infty(0,\infty)}\|\tau^{-1/2}\|_{L^{(p+1)/p}(0,1)}\|\hpsi\|_{L^{p+1}(0,\infty)}.
\]
Young's inequality gives
\[
\|k*\hpsi\|_{L^{p+1}(0,\infty)}\le\|k\|_{L^1(0,\infty)}\|\hpsi\|_{L^{p+1}(0,\infty)}.
\]
Since $H\le2^{p-1}(e^{-p\kappa s}+(k*\hpsi)^p)$, H\"older's inequality implies
\[
\int_0^\infty\hpsi(s)H(s)ds\le2^{p-1}\Big(\|\hpsi\|_{L^{p+1}(0,\infty)}\|e^{-p\kappa\cdot}\|_{L^{(p+1)/p}(0,\infty)}+\|\hpsi\|_{L^{p+1}(0,\infty)}\|k*\hpsi\|_{L^{p+1}(0,\infty)}^p\Big)<\infty.
\]
Therefore, $\Jc^*<\infty$.
\end{proof}

\begin{Remark}\label{rem:Khat}
For all $\lambda\ge0$, put $\hat\Kc^*:=\sup_{T>0}\int_0^TK(T-s)\hpsi(s)ds$. Since $\kappa\ge0$ and $\beta=\hpsi e^{\kappa t}$, we have $B(s)\le e^{\kappa s}\hat\Kc^*$, and hence
\[
a(s)(1+B(s))^p\le\hpsi(s)\big(e^{-\kappa s}+\hat\Kc^*\big)^p\le(1+\hat\Kc^*)^p\hpsi(s).
\]
Therefore, $\Jc^*\le(1+\hat\Kc^*)^p\hat\Kc^*$, and Proposition \ref{prop:J} shows that $\hat\Kc^*<\infty$ is also a sufficient condition for the existence of global solutions for sufficiently small data. On the other hand, since $a=\psi_1$, we always have $\Kc^*\le\Jc^*$. When $\lambda=0$ or $p=q$, we have $\hpsi=\psi_1$ and $\hat\Kc^*=\Kc^*$, and hence $\Jc^*<\infty$ if and only if $\Kc^*<\infty$.
\end{Remark}

The next lemma is used in the proof of the necessity part of Theorem \ref{thm:sys} (iii). It shows that the solutions of a system of two ordinary differential equations blow up in finite time, whenever the coefficient $g$ satisfies a condition of the type (R) and $g^{p+1}$ is not integrable.

\begin{Lemma}\label{lem:increment}
Let $c>0$, $\kappa\ge0$, $p,q\ge1$ with $pq>1$, and $t_0\ge0$. Let $g$ be a positive and continuous function on $[t_0,\infty)$, and assume that there exists $d\in(0,1]$ such that $d\,g(t)\le g(s)\le d^{-1}g(t)$ for all $s,t\ge t_0$ with $|s-t|\le1$. Let $(x,\hat y)$ be the maximal solution of
\begin{equation}\label{eq:odeg}
x'=c\,g(t)\hat y^p,\qquad \hat y'=c\,g(t)x^q-\kappa\hat y,\qquad t>t_0,
\end{equation}
with $x(t_0)>0$ and $\hat y(t_0)\ge0$. If $\int_{t_0}^\infty g(t)^{p+1}dt=\infty$, then $(x,\hat y)$ blows up in finite time.
\end{Lemma}

\begin{proof}
Here and below, we interpret $x^q$ and $\hat y^p$ as $(x^+)^q$ and $(\hat y^+)^p$, so that the right-hand side of \eqref{eq:odeg} is locally Lipschitz continuous on $\R^2$, since $p,q\ge1$. We suppose, on the contrary, that $(x,\hat y)$ exists on $[t_0,\infty)$. Since
\[
\hat y(s)=e^{-\kappa(s-t)}\hat y(t)+\int_t^se^{-\kappa(s-r)}c\,g(r)x(r)^qdr,\qquad s\ge t\ge t_0,
\]
the function $\hat y$ is nonnegative, and hence $x$ is nondecreasing and positive. Put $\nu:=(pq-1)/(p+1)$ and $\omega:=(q+1)/(p+1)$.

\emph{Step 1.} Let $t\ge t_0$ and $s\in[t,t+1]$. Then
\[
\hat y(s)\ge\int_t^se^{-\kappa(s-r)}c\,g(r)x(r)^qdr\ge ce^{-\kappa}d\,g(t)x(t)^q(s-t).
\]
Hence we obtain
\begin{equation}\label{eq:step1}
x(t+1)\ge x(t)+\int_t^{t+1}c\,g(s)\hat y(s)^pds\ge x(t)+c_2g(t)^{p+1}x(t)^{pq},\qquad c_2:=\frac{c^{p+1}d^{p+1}e^{-p\kappa}}{p+1}.
\end{equation}

\emph{Step 2.} We claim that there exists $M_1>0$, depending only on $c$, $d$, $\kappa$, $p$, and $q$, such that if $g(t)x(t)^{\nu}\ge M_1$ for some $t\ge t_0$, then $(x,\hat y)$ blows up before $t+1$. Put $L:=x(t)$ and $m:=d\,g(t)$, so that $g\ge m$ on $[t,t+1]$. The system \eqref{eq:odeg} is cooperative on $[0,\infty)^2$, since $c\,g\hat y^p$ is nondecreasing in $\hat y$ and $c\,gx^q$ is nondecreasing in $x$. Hence the comparison theorem for quasimonotone systems \cite{Wa70} shows that $(x,\hat y)\ge(\underline x,\underline y)$ on $[t,t+1]$ as long as $(\underline x,\underline y)$ exists, where $(\underline x,\underline y)$ is the solution of
\[
\underline x'=cm\,\underline y^p,\qquad \underline y'=cm\,\underline x^q-\kappa\underline y,\qquad (\underline x,\underline y)(t)=(L,0).
\]
Put $\underline x(s)=L\tilde x(\tau)$, $\underline y(s)=L^{\omega}\tilde y(\tau)$, and $\tau=cmL^{\nu}(s-t)$. Since $\omega p-1-\nu=0$ and $q-\omega-\nu=0$, we obtain
\[
\tilde x'=\tilde y^p,\qquad \tilde y'=\tilde x^q-\varepsilon'\tilde y,\qquad (\tilde x,\tilde y)(0)=(1,0),\qquad \varepsilon':=\frac{\kappa}{cmL^{\nu}}.
\]
Let $T_0$ be the blow-up time of the solution of $\xi'=\zeta^p/2$, $\zeta'=\xi^q$ with $(\xi,\zeta)(0)=(1,0)$. Since $\xi^{q+1}/(q+1)-\zeta^{p+1}/(2(p+1))$ is constant along the solution, we have
\[
\zeta'=\Big(1+\frac{q+1}{2(p+1)}\zeta^{p+1}\Big)^{q/(q+1)},
\]
and $T_0<\infty$ follows from $(p+1)q/(q+1)>1$, which is equivalent to $pq>1$. Put $\tau_1:=2T_0$ and $\varepsilon_1:=\log2/(p\tau_1)$, and assume $\varepsilon'\le\varepsilon_1$. Then, as long as $\tau\le\tau_1$, we have
\[
\tilde y(\tau)=\int_0^\tau e^{-\varepsilon'(\tau-r)}\tilde x(r)^qdr\ge e^{-\varepsilon'\tau_1}W(\tau),\qquad W(\tau):=\int_0^\tau\tilde x(r)^qdr.
\]
Since $e^{-p\varepsilon'\tau_1}\ge1/2$, we obtain $\tilde x'\ge W^p/2$ and $W'=\tilde x^q$. By the comparison theorem again, we have $(\tilde x,W)\ge(\xi,\zeta)$, and hence $\tilde x$ blows up at a time not exceeding $T_0<\tau_1$. Returning to the original time variable, we see that $\underline x$, and hence $x$, blows up before $t+T_0/(cmL^{\nu})$. Therefore, if $cmL^{\nu}\ge\max\{\tau_1,\kappa/\varepsilon_1\}$, then $\varepsilon'\le\varepsilon_1$ and the blow-up occurs before $t+1/2$. This proves the claim with $M_1:=\max\{\tau_1,\kappa/\varepsilon_1\}/(cd)$.

\emph{Step 3.} Since $(x,\hat y)$ exists globally, Step 2 implies that $g(t)x(t)^{\nu}<M_1$ for all $t\ge t_0$. Since $\nu(p+1)=pq-1$, this means that
\[
g(t)^{p+1}x(t)^{pq-1}<M_1^{p+1},\qquad t\ge t_0.
\] Put $t_n:=t_0+n$, $x_n:=x(t_n)$, $g_n:=g(t_n)$, and $w_n:=c_2g_n^{p+1}x_n^{pq-1}$. Then $0\le w_n<W_0:=c_2M_1^{p+1}$, and \eqref{eq:step1} gives $x_{n+1}\ge x_n(1+w_n)$. Put $z_n:=x_n^{1-pq}>0$. By the convexity of $w\mapsto(1+w)^{1-pq}$, we have $(1+w)^{1-pq}\le1-c_3w$ for $0\le w\le W_0$, where $c_3:=(1-(1+W_0)^{1-pq})/W_0>0$. Hence
\[
z_{n+1}\le z_n(1+w_n)^{1-pq}\le z_n-c_3z_nw_n=z_n-c_2c_3g_n^{p+1}.
\]
By the assumption on $g$, we have $g_n^{p+1}\ge d^{p+1}\int_{t_n}^{t_{n+1}}g(t)^{p+1}dt$, and hence $\sum_ng_n^{p+1}=\infty$. Therefore, $z_n\to-\infty$ as $n\to\infty$, which contradicts $z_n>0$.
\end{proof}

Now, we prove the remaining parts of Theorem \ref{thm:sys}.

\begin{proof}[Proof of Theorem \ref{thm:sys} (ii), (iii), and (iv)]
(ii) This follows from Lemma \ref{lem:Lp1} and Proposition \ref{prop:J}.

(iii) If $\lambda>0$ and $\hpsi\in L^{p+1}(0,\infty)$, then (ii) gives global solutions for sufficiently small data. Hence it is enough to show that every solution with $(u_0,v_0)\not\equiv(0,0)$ blows up in finite time, whenever $\hpsi\notin L^{p+1}(0,\infty)$. Note that this part does not use $\lambda>0$. Assume $\hpsi\notin L^{p+1}(0,\infty)$ and let $(u_0,v_0)\not\equiv(0,0)$. Then $\hpsi$ is not identically zero on $[t_R,\infty)$. If $\hpsi(t)=0$ for some $t\ge t_R$, then (R) implies $\hpsi=0$ on $[t_R,\infty)\cap[t-1,t+1]$, and repeating this argument, we obtain $\hpsi\equiv0$ on $[t_R,\infty)$, which is a contradiction. Hence $\hpsi>0$ on $[t_R,\infty)$.

Put $t_1:=t_R+1$, and let $X$ and $Y$ be as in the proof of (i). Put $b_u:=c_0c(u_0,t_1)$ if $u_0\not\equiv0$ and $b_u:=0$ otherwise, and define $b_v$ in the same way. Since $K\ge1$, the same calculation as in the proof of Proposition \ref{prop:quant} (b) gives
\begin{equation}\label{eq:XY2}
X(t)\ge b_u+c_1\int_{t_1}^ta(s)Y(s)^pds,\qquad Y(t)\ge b_v+c_1\int_{t_1}^t\beta(s)X(s)^qds,\qquad t_1\le t<T^*.
\end{equation}
Let $(x,y)$ be the maximal solution of
\[
x'=c_1a(t)y^p,\qquad y'=c_1\beta(t)x^q,\qquad (x,y)(t_1)=(b_u,b_v),
\]
and let $[t_1,T_{\rm ode})$ be its existence interval. We show that $T_{\rm ode}\ge T^*$ and $(x,y)\le(X,Y)$ on $[t_1,T^*)$. Fix $T\in(t_1,T^*)$, and define the map $\mathcal T$ on pairs of nonnegative continuous functions on $[t_1,T]$ by
\[
\mathcal T(\tilde X,\tilde Y)(t):=\Big(b_u+c_1\int_{t_1}^ta(s)\tilde Y(s)^pds,\ b_v+c_1\int_{t_1}^t\beta(s)\tilde X(s)^qds\Big).
\]
Then $\mathcal T$ is monotone, and $(X,Y)\ge\mathcal T(X,Y)$ on $[t_1,T]$ by \eqref{eq:XY2}. Hence the sequence $\mathcal T^n(X,Y)$ is nonincreasing and bounded below by $(b_u,b_v)$. By the monotone convergence theorem, its limit is a continuous solution of $(\tilde X,\tilde Y)=\mathcal T(\tilde X,\tilde Y)$ on $[t_1,T]$, which is bounded above by $(X,Y)$. Since the right-hand side of the above system is locally Lipschitz continuous for $p,q\ge1$, the limit coincides with $(x,y)$. Hence $(x,y)$ exists on $[t_1,T]$ and $(x,y)\le(X,Y)$ there. Since $T\in(t_1,T^*)$ is arbitrary, we obtain $T_{\rm ode}\ge T^*$ and $(x,y)\le(X,Y)$ on $[t_1,T^*)$.

Now, put $\hat y(t):=e^{-\kappa t}y(t)$. By \eqref{eq:abhat}, we have $ay^p=\hpsi\hat y^p$ and $e^{-\kappa t}\beta x^q=\hpsi x^q$, and hence
\begin{equation}\label{eq:ode2}
x'=c_1\hpsi(t)\hat y^p,\qquad \hat y'=c_1\hpsi(t)x^q-\kappa\hat y,\qquad t_1<t<T_{\rm ode}.
\end{equation}
Since $\hpsi>0$ on $[t_1,\infty)$ and $(b_u,b_v)\neq(0,0)$, we have $x(t)>0$ for $t\in(t_1,T_{\rm ode})$. If $T_{\rm ode}\le t_1+1$, then $T^*\le T_{\rm ode}<\infty$. Otherwise, we apply Lemma \ref{lem:increment} with $g=\hpsi$, $c=c_1$, and $t_0:=t_1+1$. Since $\int_{t_0}^\infty\hpsi(t)^{p+1}dt=\infty$, Lemma \ref{lem:increment} implies $T_{\rm ode}<\infty$, and hence $T^*\le T_{\rm ode}<\infty$.

(iv) Assume $\lambda=0$. Then $\kappa=c^*=0$, $a=\beta=\hpsi=\psi_1=\psi$, and $B=\Kc$. If $\Kc^*<\infty$, then $\Jc^*\le(1+\Kc^*)^p\Kc^*<\infty$, and Proposition \ref{prop:J} gives global solutions for sufficiently small data.

Next, assume $\Kc^*=\infty$. We suppose, on the contrary, that there is a global solution $(u,v)$ with $(u_0,v_0)\not\equiv(0,0)$. Let $X$, $Y$, $b_u$, and $b_v$ be as in the proof of (i). By \eqref{eq:XY} with $a=\beta=\psi$, we have
\[
X(t)\ge b_u+c_1\int_1^tK(t-s)\psi(s)Y(s)^pds,\qquad Y(t)\ge b_v+c_1\int_1^tK(t-s)\psi(s)X(s)^qds,\qquad t\ge1.
\]
Fix $T>1$ and put $h(t):=c_1K(T-t)\psi(t)$ for $1\le t<T$. Then $h\in L^1(1,T)$. Define
\[
\Phi_X(t):=\int_1^th(s)Y(s)^pds,\qquad \Phi_Y(t):=\int_1^th(s)X(s)^qds,\qquad t\in[1,T].
\]
As in the proof of Lemma \ref{lem:frozen}, we have $X\ge b_u+\Phi_X$ and $Y\ge b_v+\Phi_Y$ on $[1,T]$, and hence
\begin{equation}\label{eq:Phi}
\Phi_X'\ge h(b_v+\Phi_Y)^p,\qquad \Phi_Y'\ge h(b_u+\Phi_X)^q\qquad\text{a.e. in }(1,T).
\end{equation}
Let $(\xi,\zeta)$ be the maximal solution of $\xi'=(b_v+\zeta)^p$, $\zeta'=(b_u+\xi)^q$ with $(\xi,\zeta)(0)=(0,0)$, and let $\rho_*$ be its blow-up time. We note that $\rho_*<\infty$. Indeed, $\tilde\xi:=b_u+\xi$ and $\tilde\zeta:=b_v+\zeta$ satisfy $\tilde\xi'=\tilde\zeta^p$ and $\tilde\zeta'=\tilde\xi^q$ with $(\tilde\xi,\tilde\zeta)(0)=(b_u,b_v)\neq(0,0)$, so that $\tilde\xi$ and $\tilde\zeta$ are positive and nondecreasing on $(0,\rho_*)$. If $\rho_*=\infty$, then $\tilde\zeta'\ge\tilde\xi(1)^q>0$ on $[1,\infty)$, and hence $\tilde\zeta\to\infty$. Since $\tilde\xi^{q+1}/(q+1)-\tilde\zeta^{p+1}/(p+1)$ is constant, we obtain $\tilde\zeta'=\tilde\xi^q\ge c'\tilde\zeta^{(p+1)q/(q+1)}$ for large $\tilde\zeta$ with some $c'>0$, and $(p+1)q/(q+1)>1$ implies that $\tilde\zeta$ blows up in finite time, which is a contradiction. Also, both $\xi$ and $\zeta$ tend to infinity at the blow-up time by the above conservation law.

Put $\rho(t):=\int_1^th(s)ds$ for $t\in[1,T]$. Then $(\bar\xi,\bar\zeta):=(\xi\circ\rho,\zeta\circ\rho)$ is absolutely continuous and satisfies $\bar\xi'=h(b_v+\bar\zeta)^p$ and $\bar\zeta'=h(b_u+\bar\xi)^q$ almost everywhere, as long as $\rho(t)<\rho_*$. We claim that $(\Phi_X,\Phi_Y)\ge(\bar\xi,\bar\zeta)$ as long as $\rho(t)<\rho_*$. Fix $t_2\in(1,T]$ with $\rho(t_2)<\rho_*$, and let $L_0$ be a Lipschitz constant of $r\mapsto r^p$ and $r\mapsto r^q$ on $[0,b_u+b_v+\bar\xi(t_2)+\bar\zeta(t_2)]$. Put $P:=(\bar\xi-\Phi_X)^+$ and $Q:=(\bar\zeta-\Phi_Y)^+$. By \eqref{eq:Phi}, we have
\[
P'\le h\big((b_v+\bar\zeta)^p-(b_v+\Phi_Y)^p\big)^+\le hL_0Q,\qquad Q'\le hL_0P\qquad\text{a.e. in }(1,t_2).
\]
Since $P(1)=Q(1)=0$ and $h\in L^1(1,t_2)$, Gronwall's inequality gives $P=Q=0$ on $[1,t_2]$, which proves the claim. Now, if $\rho(T)\ge\rho_*$, then there exists $t_*\in(1,T]$ such that $\rho(t)<\rho_*$ for $t<t_*$ and $\rho(t_*)=\rho_*$. Then $\Phi_X(t)\ge\xi(\rho(t))\to\infty$ as $t\to t_*^-$, which contradicts the boundedness of $\Phi_X$ on $[1,T]$. Hence we obtain
\[
c_1\int_1^TK(T-s)\psi(s)ds=\rho(T)<\rho_*
\]
for all $T>1$. Then the same argument as in the proof of Theorem \ref{thm:main} (ii) shows $\Kc^*<\infty$, which is a contradiction.
\end{proof}

\subsection{Remarks on the condition (R)}

We give some remarks on the condition (R).

\begin{Remark}\label{rem:spike2}
The condition (R) cannot be removed in the last statement of Theorem \ref{thm:sys} (iii). Indeed, let $p>q\ge1$ with $pq>1$, let $\Lambda$ be the function in Example \ref{ex:spike}, and put
\[
\hpsi(t):=\sum_{k=2}^\infty k\,\Lambda\big((t-k+\delta_k)/\delta_k\big),\qquad \delta_k:=k^{-(p+2)},\qquad \psi(t):=e^{c^*t}\hpsi(t).
\]
Then $\psi$ is continuous and $\int_0^\infty\hpsi(t)dt=\sum_{k\ge2}k^{-(p+1)}<\infty$. Each time window of unit length meets at most two of the supports $[k-\delta_k,k]$, and
\[
\int_{t-1}^t\frac{k\,\Lambda\big((s-k+\delta_k)/\delta_k\big)}{\sqrt{t-s}}ds\le4k\delta_k^{1/2}=4k^{-p/2}\le4,\qquad t\ge1.
\]
Hence the proof of Proposition \ref{prop:equiv} with $\psi_1$ replaced by $\hpsi$ gives $\hat\Kc^*<\infty$, and Remark \ref{rem:Khat} shows that there is a global solution to \eqref{S} for sufficiently small data. On the other hand, we have
\[
\int_0^\infty\hpsi(t)^{p+1}dt=\frac{2^{p+1}}{p+2}\sum_{k\ge2}\frac1k=\infty.
\]
\end{Remark}

\begin{Remark}\label{rem:RM}
The condition (M) in \cite{CH26} requires that there exist $\alpha_0>0$, $d_1>0$, and $d_2>0$ such that $d_1e^{-\alpha_0t}\hpsi(t)\le e^{-\alpha_0s}\hpsi(s)$ and $e^{\alpha_0s}\hpsi(s)\le d_2e^{\alpha_0t}\hpsi(t)$ for all $0\le s\le t$. If (M) holds, then (R) holds with $t_R=0$ and $d:=\min\{d_1,d_2^{-1}\}e^{-\alpha_0}$. Conversely, assume (R), where we may assume $d<1$ by replacing $d$ with a smaller number. For $t_R\le s\le t$, chaining the inequalities in (R) over at most $t-s+1$ windows gives
\[
d^{\,t-s+1}\hpsi(t)\le\hpsi(s)\le d^{-(t-s+1)}\hpsi(t),
\]
which is (M) on $[t_R,\infty)$ with $\alpha_0:=\log(1/d)$, $d_1:=d$, and $d_2:=d^{-1}$. Hence (R) is equivalent to (M) restricted to $[t_R,\infty)$.
\end{Remark}

\begin{Remark}\label{rem:interior}
Our method also applies to the system $u_t=\Delta u+\psi(t)v^p$, $v_t=\Delta v+\psi(t)u^q$ in $\Omega$ under the Dirichlet boundary condition studied in \cite{CH26}, where $\lambda$ is replaced by the first Dirichlet eigenvalue $\lambda_1$. First, Lemma \ref{lem:increment} gives a short proof of the necessity part of \cite[Theorem 1.4]{CH26}. Indeed, let $(u,v)$ be a nontrivial solution, and let $\phi_1$ be the first Dirichlet eigenfunction normalized by $\int_\Omega\phi_1dx=1$. By Jensen's inequality, $X(t):=e^{\lambda_1t}\int_\Omega u(x,t)\phi_1(x)dx$ and $Y(t):=e^{\lambda_1t}\int_\Omega v(x,t)\phi_1(x)dx$ satisfy \eqref{eq:XY2} with $c_1=1$, $b_u=X(t_1)$, and $b_v=Y(t_1)$, where $(X(t_1),Y(t_1))\neq(0,0)$ by the strong maximum principle. Then the argument in the proof of Theorem \ref{thm:sys} (iii) shows that every nontrivial solution blows up in finite time, whenever $\hpsi\notin L^{p+1}(0,\infty)$ and $\hpsi$ satisfies (R). Since (R) is equivalent to (M) on $[t_R,\infty)$ by Remark \ref{rem:RM}, this simplifies the proof in \cite{CH26} but does not weaken the assumption. Second, the interior versions of Proposition \ref{prop:J} and Lemma \ref{lem:Lp1}, in which $K$ is replaced by $1$, show that the sufficiency part of \cite[Theorem 1.4]{CH26} holds without the condition (M). That is, if $p>q$ and $\hpsi\in L^{p+1}(0,\infty)$, then this system has global solutions for sufficiently small data.
\end{Remark}

\subsection{A conjecture and open problems}

We close this paper with a conjecture and some open problems. For the system \eqref{S} with $p>q$, Theorem \ref{thm:sys} (iii) requires the regularity condition (R), and Remark \ref{rem:spike2} shows that this condition cannot be removed. On the other hand, Proposition \ref{prop:J} shows that $\Jc^*<\infty$ is sufficient for the existence of global solutions without any regularity condition on $\hpsi$. If (R) holds, then $(k*\hpsi)(s)\ge e^{-\kappa}d\,\hpsi(s)$ for $s\ge t_R+1$, and hence \eqref{eq:aB} gives $a(1+B)^p\ge(e^{-\kappa}d)^p\hpsi^{p+1}$ on $[t_R+1,\infty)$. Combining this with Lemma \ref{lem:Lp1}, we see that $\Jc^*<\infty$ if and only if $\hpsi\in L^{p+1}(0,\infty)$, whenever $\lambda>0$ and (R) holds. Also, when $\lambda=0$ or $p=q$, Remark \ref{rem:Khat} shows that $\Jc^*<\infty$ if and only if $\Kc^*<\infty$, so that the criterion $\Jc^*<\infty$ is already proved in Theorem \ref{thm:sys} (i) and (iv). This suggests the following conjecture.

\begin{Conjecture}\label{conj}
Assume (H1)-(H3), $\lambda>0$, and $p>q\ge1$ with $pq>1$. Then there is a global solution to \eqref{S} for sufficiently small data if and only if $\Jc^*<\infty$. Moreover, if $\Jc^*=\infty$, then every solution of \eqref{S} with $(u_0,v_0)\not\equiv(0,0)$ blows up in finite time.
\end{Conjecture}

In $\Jc$, the outer kernel $K$ describes the boundary layer of the first component, while the inner kernel $k$ in the proof of Lemma \ref{lem:Lp1} describes both the boundary layer and the relaxation of the second component. Lemma \ref{lem:increment} uses the regularity of $g$ in all of its steps, so that it does not apply to functions $\psi$ with spikes such as the one in Remark \ref{rem:spike2}. Conjecture \ref{conj} is the boundary version of the corresponding problem for the reaction-diffusion systems without regularity conditions.

Next, we mention some open problems. The first one is the mixed problem in which $\Gamma_1$ and $\Gamma_2$ meet. In this case, $\phi$ vanishes at the junction, and the lower estimate in Lemma \ref{lem:layer} (b) fails near the junction. The infimum of $u/\phi$ on $\Gamma_1$ may replace the minimum of the trace of $u$.

The second one is the problem in unbounded domains such as the half space and exterior domains. In the half space, there is no spectral gap, and the boundary layer factor behaves like $t^{-1/2}$ for all $t>0$. A heuristic computation suggests that the criterion becomes
\[
\int_1^\infty\psi(t)t^{-N(p-1)/2-1/2}dt<\infty
\]
together with a local condition of Kato type. When $\psi\equiv1$, this gives the Fujita exponent $1+1/N$ obtained in \cite{DFL94,GL96,HY96a}.

The third one is the problem for quasilinear operators such as the $m$-Laplace operator. Since the heat kernel is not available in this case, a different approach based on eigenvalue estimates as in \cite{CH22} would be needed.


\section*{Declaration of competing interest}
The author declares that there is no conflict of interests regarding the publication of this paper.

\section*{Data availability}
No data was used for the research described in the article.

\section*{Acknowledgments}
This work was supported by a Global - Learning \& Academic research institution for Master’s·PhD students, and Postdocs(G-LAMP) Program of the National Research Foundation of Korea (NRF) grant funded by the Ministry of Education(No. RS-2025-25442252).

\section*{Declaration of generative AI and AI-assisted technologies in the writing process}
In this work, the author used generative AI tools to edit the manuscript for readability, including sentence-level rewording, tightening of prose, and checking consistency of notation and terminology across sections. After using this tool, the author reviewed and edited the content as needed and takes full responsibility for the content of the published article. All AI-assisted edits were reviewed against the original drafts and no proof step or mathematical claim was introduced by an AI tool.

\end{document}